\documentclass[11pt]{article}

\usepackage[letterpaper,margin=1in]{geometry}
\usepackage[utf8]{inputenc} 
\usepackage[T1]{fontenc}    
\usepackage[hypertexnames=false]{hyperref}       
\usepackage{url}            
\usepackage{booktabs}       
\usepackage{amssymb, amsthm, amsfonts, amsmath, mathtools, thm-restate}     
\usepackage{thm-restate}
\usepackage{xspace}
\usepackage{caption}
\theoremstyle{plain}
\newtheorem{theorem}{Theorem}[section]

\usepackage{nicefrac}     
\usepackage{microtype}      
\usepackage{xcolor}      

\definecolor{otherlightblue}{RGB}{0, 100, 200}
\definecolor{otherblue}{RGB}{0, 50, 100}
\definecolor{othergreen}{RGB}{60, 120, 0}

\hypersetup{
	colorlinks=true,
	pdfpagemode=UseNone,
	citecolor=magenta,
	linkcolor=otherlightblue,
	urlcolor=magenta
}
\usepackage{etoolbox}
\usepackage{algorithm}
\usepackage[noend]{algpseudocode}
\usepackage[
backref=true,
natbib=true,
style=numeric-comp,
giveninits=false, 
maxbibnames = 99, 
maxalphanames=8,
sorting=ynt
]{biblatex}
\usepackage[capitalize, nameinlink]{cleveref}

\crefname{ALG@line}{line}{lines}
\Crefname{ALG@line}{Line}{Lines}
\crefalias{ALG@line}{line}
\makeatletter
\AddToHook{env/algorithmic/begin}{\def\@currentcounter{ALG@line}}
\makeatother
\Crefname{line}{Line}{Lines} 
\Crefname{procedure}{}{}
\creflabelformat{procedure}{(#2#1#3)}
\Crefname{prob}{}{}
\creflabelformat{prob}{(#2#1#3)}
\Crefname{ineq}{}{}
\creflabelformat{ineq}{(#2#1#3)}
\Crefname{equation}{}{}
\creflabelformat{equation}{(#2#1#3)}
\global\long\def\norm#1{\|#1\|}%
\global\long\def\normsq#1{\|#1\|^{2}}%
\global\long\def\inner#1#2{\langle#1,#2\rangle}%
\global\long\def\grad{\nabla}%
\DeclareMathOperator*{\argmin}{argmin}
\global\long\def\R{\mathbb{R}}%
\global\long\def\R{\mathbb{R}}%
\global\long\def\defeq{\stackrel{\mathrm{def}}{=}}%

\newcommand{\ddf}{D f}
\newcommand{\gradf}{\nabla f}
\global\long\def\E{\mathbb{E}}%

\global\long\def\dom{\text{dom}}%

\newcommand{\updatebest}{\texttt{UpdateBest}}
\newcommand{\varbest}{\varepsilon_{\mathrm{best}}}
\newcommand{\xbest}{x_{\mathrm{best}}}
\newcommand{\gbest}{g_{\mathrm{best}}}
\newcommand{\jbest}{j_{\mathrm{best}}}
\newcommand{\anytimeinfwcallslogfactor}{C_1}
\newcommand{\anytimeoraclecallslogfactor}{C_2}
\newcommand{\stdoracle}{\mathbb{O}_{\textrm{f}}}
\newcommand{\nonstdoracle}{\mathbb{O}_{\textrm{ns}}}

\newcommand{\algmargin}{1em}
\algnewcommand{\parState}[1]{\State%
  \parbox[t]{\dimexpr\linewidth-\algmargin}{\strut #1\strut}}

\numberwithin{equation}{section}
\numberwithin{figure}{section}
\theoremstyle{plain}
\newtheorem{thm}{\protect\theoremname}[section]
\newtheorem{importedthm}[thm]{\protect\importedtheoremname}

\theoremstyle{plain}

\theoremstyle{plain}
\newtheorem{lem}[thm]{\protect\lemmaname}
\theoremstyle{plain}

\theoremstyle{plain}

\theoremstyle{plain}
\newtheorem{defn}[thm]{\protect\definitionname}
\theoremstyle{plain}

\theoremstyle{plain}
\ifx\proof\undefined
\newenvironment{proof}[1][\protect\proofname]{\par
	\normalfont\topsep6\p@\@plus6\p@\relax
	\trivlist
	\itemindent\parindent
	\item[\hskip\labelsep\scshape #1]\ignorespaces
}{%
	\endtrivlist\@endpefalse
}
\providecommand{\proofname}{Proof}
\fi
\theoremstyle{plain}
\newtheorem{cor}[thm]{\protect\corollaryname}

\makeatother

\providecommand{\corollaryname}{Corollary}
\providecommand{\definitionname}{Definition}
\providecommand{\lemmaname}{Lemma}
\providecommand{\remarkname}{Remark}
\providecommand{\theoremname}{Theorem}
\providecommand{\importedtheoremname}{Imported Theorem}
\providecommand{\assumptionname}{Assumption}
\providecommand{\propositionname}{Proposition}

\newcommand{\conv}{\mathrm{conv}\,}

\newcommand\numberthis{\addtocounter{equation}{1}\tag{\theequation}} 
\algrenewcommand{\algorithmicrequire}{\textbf{Input:}}
\algrenewcommand{\algorithmicensure}{\textbf{Output:}}

\newcommand{\mningd}{\texttt{MinNorm}\mbox{-}\texttt{INGD}\xspace}
\newcommand{\mninfw}{\texttt{Inner\mbox{-}INFW}\xspace}
\newcommand{\infw}{\texttt{INFW}\xspace}
\newcommand{\ingd}{\texttt{INGD}\xspace}

\newcommand{\mnperturbedfw}{\texttt{FO\mbox{-}Inner\mbox{-}INFW}\xspace}

\newcommand{\anytimefw}{\texttt{Anytime\mbox{-}INFW}\xspace}

\newcommand{\stoptimeanytimemninfw}{\tau_{\mnperturbedfw}}

\newcommand{\certlist}{\mathcal{C}}

\newcommand{\basegrad}{g^{-}}
\newcommand{\doublegrad}{g^{+}}
\newcommand{\epsti}{\varepsilon_{t,i}}
\newcommand{\doublegradti}{g^{+}_{t, i}}
\newcommand{\basegradti}{g^{-}_{t, i}}

\newcommand{\nonstdgrad}{G}

\newcommand{\mnnorm}{\texttt{MinNorm}\xspace}

\def\colorful{1}
\ifnum\colorful=1
\newcommand\new[1]{{\color{blue} #1}}
\newcommand\pswt[1]{\textcolor{teal}{}}
\newcommand\toedit[1]{{\textbf{ [{\textcolor{red} {EDIT}}: {#1}]}}}

\newcommand\jim[1]{\textcolor{red}{\textbf{Jim: #1}}}
\newcommand\song[1]{\textcolor{blue}{\textbf{Song: #1}}}

\newcommand\pswttodo[1]{\textcolor{red}{{TODO: #1}}}

\else

\newcommand\jim[1]{\textcolor{red}{}
\newcommand\song[1]{\textcolor{blue}{}
\newcommand\pswttodo[1]{}

\newcommand\toedit[1]{}
\newcommand\new[1]{}
\newcommand\pswt[1]{\textcolor{teal}{}}
\newcommand\todo[1]{}
\fi

\title{A Parameter-Free Anytime Algorithm for Goldstein Stationarity}

\author{
Swati Padmanabhan\thanks{Department of Industrial and Systems Engineering,
University of Minnesota Twin Cities. \texttt{pswt@umn.edu}}
\and
Zitao Song\thanks{Department of Computer Science,
Purdue University. \texttt{song903@purdue.edu}}
\and
Zhe Zhang\thanks{School of Industrial Engineering,
Purdue University. \texttt{zhan5111@purdue.edu}}
}

\date{}

\makeatletter
\renewcommand{\@makefntext}[1]{%
  \noindent\llap{\@makefnmark\hspace{0.5em}}#1%
}
\patchcmd{\HyOrg@maketitle}
  {\hb@xt@1.8em{\hss\@textsuperscript{\normalfont\@thefnmark}}}
  {\hb@xt@0.65em{\@textsuperscript{\normalfont\@thefnmark}\hss}}
  {}
  {\typeout{WARNING: Affiliation footnote patch failed}}
\makeatother
\begin{document}

\begingroup
\renewcommand{\thefootnote}{}
\footnotetext{Authors are listed in alphabetical order. A preliminary version of this paper was accepted to NeurIPS 2026.}
\endgroup

\maketitle

\begin{abstract}
 We study the problem of finding a $(\delta, \varepsilon)$-stationary   point for a given nonsmooth nonconvex Lipschitz function. This problem has recently garnered significant attention, with several non-asymptotic convergence guarantees. However, existing methods for such guarantees require prior knowledge of problem parameters and lack anytime    convergence. Our work addresses these issues by providing a first-order algorithm with two properties:  
  Firstly, our algorithm is parameter-free (i.e., with update rules that neither require nor estimate the Lipschitz constant); secondly, it generates a sequence of 
  $(\varepsilon, \varepsilon)$-stationary points with monotonically 
  decreasing $\varepsilon$. This algorithm matches, up to logarithmic factors, the best known dimension-free oracle complexity for finding an $(\varepsilon,\varepsilon)$-stationary point using exact first-order oracles.  Central to our result is a novel conceptual connection to the classic Frank-Wolfe algorithm. 
\end{abstract}

\newpage

\section{Introduction}
We consider the problem of minimizing a  Lipschitz function under first-order oracle access: \[\min_{x\in\R^d} f(x), \] where $f:\R^d\to\R$ is not assumed to be  smooth or convex. This  encompasses a broad class of nonsmooth nonconvex objectives arising in optimization and machine learning, including those with  max-type operators, nonsmooth regularizers, or piecewise-smooth modeling components.  
Our goal is to provide   \emph{non-asymptotic} convergence guarantees for this general function class. 

\looseness=-1While such guarantees have been well-established for  problems like smooth, convex, or weakly convex minimization\citep{ghadimi2013stochastic, reddi2016stochastic, jin2017escape,
allen2018make, carmon2018accelerated, davis2018subgradient, fang2018spider,
zhou2018stochastic},  they face fundamental barriers when it comes to arbitrary nonsmooth nonconvex Lipschitz functions: global minimization is known to be intractable~\cite{nemirovskij1983problem}, with local guarantees also being limited. For instance, finite-time  $\varepsilon$-stationarity (approximate Clarke stationarity) is impossible~\cite{zhang2020complexity}, and even getting \emph{near} an approximate stationary point
can necessitate  the number of queries to be exponential in problem dimension~\cite{shamir2020can,kornowski2022oracle}. These barriers motivate weaker, but algorithmically tractable, notions of stationarity. 

One tractable solution concept for this class is $(\delta, \varepsilon)$-stationarity~\cite{goldstein1977optimization} (also called ``Goldstein stationarity''). 
Informally, a point $x\in\R^d$ is $(\delta,\varepsilon)$-stationary for a Lipschitz function $f:\R^d\to\R$ if some convex combination of Clarke subgradients of $f$ in a $\delta$-ball around $x$ has norm at most $\varepsilon$ (cf. \Cref{{defn:goldstein}}). The parameter $\delta$ controls the locality of the certificate, while $\varepsilon$ controls its size. In general, $(\delta, \varepsilon)$-stationarity is weaker than $\varepsilon$-stationarity: an $\varepsilon$-stationary point is also $(\delta, \varepsilon)$-stationary for any $\delta>0$; for an $L$-smooth function, a point that is $\left(\tfrac{\varepsilon}{3L}, \tfrac{\varepsilon}{3}\right)$-stationary is also $\varepsilon$-stationary~\cite{zhang2020complexity}. 

\looseness=-1Following the result of \citet{zhang2020complexity}, several  works~\cite{tian2022finite, davis2022gradient, cutkosky2023optimal} (cf. \Cref{appsec:relatedwork} for further discussion) have developed first-order algorithms with finite-time guarantees for finding Goldstein stationary points. Despite this progress, these methods remain parameter-dependent in two restrictive ways. 

\looseness=-1First, they treat the objective's Lipschitz constant as a parameter known to the algorithm.  Indeed, it is crucially used to set internal parameters like the convex combination weights to compute the next candidate descent direction in \citep{zhang2020complexity, tian2022finite} and the perturbation radius to avoid nondifferentiable points in~\citep{davis2022gradient}. However, the Lipschitz constant is  a global worst-case quantity, rarely known accurately in practice; an underestimate could invalidate the algorithm's complexity guarantee, while an overestimate could lead to conservative choices of the algorithm parameters. This motivates the need for parameter-free methods, whose implementation does not require knowing problem constants, though the complexity bounds may scale with them. Although  parameter-free methods have a long history in convex, online, and smooth/nonconvex optimization~\cite{orabona2014simultaneous, jun2019parameter, ivgi2023dog, defazio2023learning, lan2023optimal}, to our knowledge, for general Lipschitz objectives, no prior first-order algorithm with worst-case finite-time guarantees for Goldstein stationarity removes the need to know or estimate the Lipschitz constant.

\looseness=-1A second limitation is that prior guarantees are ``fixed-scale'', rather than ``anytime'': Existing algorithms require fixing the  parameters $\delta$ and $\varepsilon$ before the run and certify stationarity  only at that fixed scale. This is especially restrictive for Goldstein stationarity, because $\delta$ is not merely a numerical tolerance, rather it determines both the locality of the stationarity certificate and the step size  in Goldstein's descent framework (cf. \Cref{eq:goldstein-descent-conceptual-alg}).  Consequently, if chosen too small, the method may take unnecessarily small steps, resulting in   slow convergence; on the other hand, the 
$(\delta, \varepsilon)$-stationarity guarantee provided by a large $\delta$ may simply be  uninformative about local stationarity. 
Furthermore, even a $(\delta, 0)$-stationary point 
may be far from a true stationary point~\cite{shamir2020can}, and  
 the limit points generated by these algorithms may not 
achieve approximate Clarke stationarity. This motivates anytime guarantees, where a single run progressively improves the solution quality and yields a stationarity  certificate for any target accuracy. While there has been a long line of work on anytime algorithms~\cite{cutkosky2019anytime, sarkar2025optimal, alacaoglu2025towards, zhang2025anytime, orabona2015scale},  existing finite-time algorithms for Goldstein stationarity lack this guarantee. 

We therefore ask:
\[
\textit{Can we achieve Goldstein stationarity via a parameter-free first-order anytime algorithm?}
\]

\subsection{Our contributions} Our primary contribution is {an affirmative answer to the highlighted question}.  

\begin{theorem}[Informal; cf. \Cref{thm:anytime_infw}]\label{thm:informal_full}Let $f:\R^d\to\R$ be  $M$-Lipschitz and  bounded below. Fix an initial point $x_{\mathrm{init}}\in\dom(\nabla f)$ and  let $\Delta= f(x_{\mathrm{init}})-\inf_x f(x)$. We provide a first-order algorithm \anytimefw (\Cref{{alg:anytime_infw_new}}), which  does not require knowledge of $M$ and satisfies the following property:  For any $N\geq 1$, if we stop the algorithm after $N$ first-order oracle calls and return the best Goldstein stationary point found so far, then with high probability, this is an $(\varepsilon_N, \varepsilon_N)$-stationary point of $f$, where $\varepsilon_N = \widetilde{O}\left(\frac{M}{N^{1/2}} + \frac{M^{1/2}\Delta^{1/4}}{N^{1/4}}\right)$, with $\widetilde{O}$ hiding polylogarithmic factors. 
\end{theorem}

\looseness=-1For a given $\varepsilon>0$, the above rate of $\widetilde{O}(\varepsilon^{-4})$ for $(\varepsilon, \varepsilon)$-stationarity matches  the best known dimension-free rate in  the non-stochastic first-order oracle setting~\cite{tian2022finite, davis2022gradient}, while requiring neither knowledge nor estimation of the problem's Lipschitz constant (crucially used in ~\cite{tian2022finite, davis2022gradient}). Developing such a parameter-free algorithm was posed as an open question by \citet{diakonikolas2024optimization}. Moreover, \anytimefw does not require the budget of first-order oracle calls as an input; as implied by \Cref{thm:informal_full}, the algorithm can be stopped at any time to return the best certificate found so far, with a stationarity tolerance that never increases as the run progresses. Thus, our algorithm is first-order,  parameter-free, and anytime. 

\paragraph{Techniques: parameter-freeness.} \looseness=-1A natural approach to  parameter-freeness is to take an existing algorithm and apply a ``doubling'' or ``guess-and-check'' scheme to the unknown Lipschitz constant. Indeed, by increasing the estimate of the Lipschitz constant geometrically, the algorithm of ~\cite{davis2022gradient} can be made parameter-free without worsening its asymptotic oracle complexity.

\looseness=-1However, designing parameter-free algorithms that avoid searching over unknown problem parameters and associated restarts is an important desideratum in practical algorithms~\cite{khaled2023dowg, orabona2020parameterfree}. Following this principle, in this work, we eliminate the dependence on the Lipschitz constant from the algorithmic updates themselves, thereby avoiding the search over Lipschitz estimates. Our main observation is that the core computational task for finding Goldstein stationary points may be solved via the classic Frank-Wolfe algorithm~\cite{frank1956algorithm}, from which we inherit the parameter-free nature of our result. More concretely, this core task is to find a nearly minimum-norm element of the Goldstein subdifferential (cf. \Cref{{eq:def-gsubdiff}}). We formulate this as
a smooth constrained convex optimization problem (\Cref{{sec:section2}}), which is naturally amenable to the use of Frank-Wolfe. However, Frank-Wolfe crucially requires access to a linear minimization oracle over the constraint set, of which there is no explicit description in our case: this is because the Goldstein subdifferential is the convex hull of subgradients in a local neighborhood. Our new insight is that an interpolation step from prior work~\cite{zhang2020complexity} provides precisely the required stochastic substitute  (\Cref{sec:section2}). 

\paragraph{Techniques: first-order implementation.}\looseness=-1 In \Cref{{sec:section2}}, we first present the above Frank-Wolfe-based idea under the same nonstandard oracle used in \citet{zhang2020complexity}, showing the main mechanism for parameter-freeness. In \Cref{sec:perb_INGD}, we then show how to implement this method using a standard first-order oracle. As in prior gradient-sampling approaches~\cite{burke2005robust, davis2022gradient}, we perturb the point at which we query the oracle, so that the sampled point is differentiable almost surely. The technical challenge  here is doing so without knowing or estimating the Lipschitz constant (which shows up in the perturbation radius in \cite{tian2022finite, davis2022gradient}). Our Frank-Wolfe framework enables us to use a perturbation scale matching  the Frank-Wolfe stepsize such that the error introduced by perturbation remains controlled (\Cref{{lem:perturb_ingd_recursive_bound}}). 

\paragraph{Techniques: anytime convergence.} \looseness=-1Finally, in \Cref{sec:section4} we build upon the  parameter-free first-order algorithm from \Cref{sec:perb_INGD} to  develop \Cref{alg:anytime_infw_new}, which is simultaneously  parameter-free, first-order, and anytime.  The challenge here is that the radius $\delta>0$ controls both progress and certificate quality: a large radius can enable larger descent steps, while a small radius can give more local stationarity information. At each iterate, \Cref{alg:anytime_infw_new} searches over two scales during a single run, comparing the amount of guaranteed descent against the stationarity at the other scale. If at both the scales, the descent is large, then it greedily doubles the search radius; if at both scales, the stationarity is small, then it greedily halves the scale; it accepts a step only when both of these are balanced. This results in a constantly-improving trajectory: Before an $(\varepsilon, \varepsilon)$-stationary point is found, every accepted step makes $\Omega(\varepsilon^2)$ progress in function value. Since the total possible descent is bounded by the initial optimality gap $\Delta$, this yields the desired hitting-time guarantee for every $\varepsilon>0$.   

\paragraph{Experimental results.} 
We evaluate \anytimefw on fixed-batch MNIST and CIFAR-10 classification tasks, comparing against \ingd~\cite{zhang2020complexity} and ``Lipschitz Minimization'' ~\cite{kong2025lipschitz}. Across the tested settings, using an adaptive Goldstein radius significantly improves both training
loss and measured Goldstein stationarity relative to \ingd. \anytimefw is also competitive with ``Lipschitz Minimization'' without requiring Lipschitz constant as input, performing best on MNIST and lying between the two tested ``Lipschitz Minimization'' configurations on CIFAR-10.

\subsection{Notation and preliminaries}\label{sec:notation-prelims}
We let $\norm{{\cdot}}$ denote the Euclidean norm and $B_r(x)$ denote the Euclidean ball of radius $r>0$ centered at $x$, i.e.,  $B_r(x)\defeq\{y\in\R^d: \norm{x-y}\leq r\}.$ Given two vectors $x, y\in\R^d$, we use $\langle x, y\rangle$ to denote their inner product. For any nonzero  $g\in \mathbb{R}^d$, we denote its direction as $\widehat{g}\defeq \frac{g}{\|g\|}.$ Throughout, $f:\R^d\to\R$  is $M$-Lipschitz, i.e., $|f(u)-f(v)|\leq M\|u-v\|$ for all $u, v\in\R^d$ and  bounded from below; assuming $x_0$ to be our algorithm's initial iterate, we let $\Delta$ be an upper bound on  the  initial optimality gap, i.e., $f(x_{0}) - \inf_x f(x)\leq \Delta$.  We let $\dom(\nabla f)$ be the set of points where $f$ is differentiable---a full Lebesgue measure set by Rademacher's theorem~\cite{rademacher1919partielle}. Our main results assume first-order oracle access to $f$: function values may be queried at any point, and for any query point $x\in\dom(\nabla f)$: \[ \stdoracle(x):= (f(x), \nabla f(x)).\numberthis\label{eq:standard-oracle-def}\]  To illustrate our Frank-Wolfe-based idea, \Cref{sec:section2} proves our results using a nonstandard oracle $\nonstdoracle$ as defined in \Cref{eq:nonstandard-oracle-def}. 

\paragraph{Clarke subgradient.} The {Clarke subdifferential}~\cite{clarke1990optimization, rockafellar2009variational} is defined as: \[\partial f(x)=\conv\left\{\lim_{i\to \infty} \nabla f(x_i): x_i\to x, ~x_i\in \dom(\nabla f)\right\}. \numberthis\label{def:clarke-subdiff}\] An element of the Clarke subdifferential is called a Clarke subgradient (and denoted $f^\prime$).  Further, a point $x$ is $\varepsilon$-Clarke stationary if $\min \{\norm{g} \, | \, g\in \partial f(x) \} \le \varepsilon$. Next, the directional derivative $\ddf(x;u)$  of $f$ at $x$ in the direction $u$ is defined as    $\ddf(x;u)=\lim_{t\downarrow 0}\frac{f(x+tu)-f(x)}{t}$, whenever the limit exists. 
 Assuming that the directional derivative of $f$ exists at some point $x$ in the direction $u$, there exists a Clarke subgradient $g\in \partial f(x)$ such that \[ \langle g, u \rangle = \ddf(x; u).\numberthis\label{eq:dd-gsg}\]

\paragraph{Goldstein stationarity.} We now define the  $\delta$-Goldstein subdifferential and $(\delta, \varepsilon)$-stationarity. 
\begin{defn}[\citet{goldstein1977optimization}]
\label{defn:goldstein}
Consider a Lipschitz function $f:\mathbb{R}^{d} \to \mathbb{R}$, a point $x \in \mathbb{R}^{d} $, and radius  $\delta > 0$. Let $\partial f$ denote the Clarke subdifferential as in \Cref{{def:clarke-subdiff}}. Then the $\delta$-\text{Goldstein subdifferential} of $f$ at $x$ is given by: \[
\partial_\delta f(x)
\defeq
\conv\Big(\bigcup_{y\in B_\delta(x)} \partial f(y)\Big).\numberthis\label{eq:def-gsubdiff}
\]A point $x$ is called \textit{$(\delta,\varepsilon)$-stationary} 
if $\mathrm{dist}(0, \partial_{\delta}f(x))\leq\varepsilon$, i.e., $\min_{g\in\partial_{\delta}f(x)}\norm{g}_2 \leq\varepsilon$, and we call any $g\in\partial_\delta f(x)$ with $\norm{g}\leq \varepsilon$ the associated \textit{$(\delta,\varepsilon)$-stationarity certificate}.
\end{defn}
In other words,  $\partial_{\delta} f(x)$  is the convex hull of all Clarke subgradients of $f$ at points within 
a $\delta$-ball around $x$. 
We use ``Goldstein subgradient'' to mean an element of the $\delta$-Goldstein subdifferential. We extend the above definition to $\delta=0$ by setting $\partial_0 f(x):=\partial f(x)$.

\looseness=-1Along with this solution concept, \citet{goldstein1977optimization} also provided an algorithm template to find such a point, based on the observation that the value of the objective $f$  decreases upon taking a step in the (negative) direction of the shortest vector of the $\delta$-Goldstein subdifferential at the current iterate:  

\begin{importedthm}[\cite{goldstein1977optimization}]
\label{lem:desc}
Fix a point $x$ and $\delta>0$. Let $g^{\star}(x) = \mnnorm(x, \delta)\coloneqq \argmin_{g\in\partial_{\delta} f(x)} \|g\|$.  
If $g^{\star}(x) \ne 0$, then we have $f\left(x-\delta \frac{{g}^\star(x)}{\|{g}^\star(x)\|}\right) -f(x)\le- \delta \norm{g^\star(x)} $. 
\end{importedthm}%
Hence, for any given $\delta>0$ and $x_t$ at which $\|g_t\|\neq0$, \cite{goldstein1977optimization} proposed the following  update rule 
\begin{align}
    &x_{t+1} \coloneqq x_t - \delta \frac{g_t}{\|g_t\|}, \; \text{ where } g_t =  \argmin_{g \in \partial_{\delta} f(x_t)} \|g\|. \numberthis\label[procedure]{eq:goldstein-descent-conceptual-alg} 
\end{align} If $\|g_t\|\leq\varepsilon$, then $x_t$ is already $(\delta, \varepsilon)$-stationary. Otherwise, by \Cref{lem:desc}, each successful descent step decreases  $f$ by at least $\Omega(\delta\varepsilon)$; therefore, after at most $O(\Delta\delta^{-1}\varepsilon^{-1})$ steps, we reach a $(\delta,\varepsilon)$-stationary point. Like most prior works on algorithms for Goldstein stationarity~\cite{zhang2020complexity, tian2022finite, davis2022gradient}, we also follow this descent template. The core computational task then reduces to computing the approximate shortest vector of the current Goldstein subdifferential, which we tackle in  \Cref{sec:section2}.

\section{A parameter-free framework via Frank-Wolfe}\label{sec:section2}
As noted in \Cref{{eq:goldstein-descent-conceptual-alg}}, the ideal   subroutine in  algorithms to find a Goldstein stationary point computes a shortest vector of the current Goldstein subdifferential. Fix a current iterate $x$  and radius $\delta$ in the framework  
\Cref{{eq:goldstein-descent-conceptual-alg}}; then we formulate this subroutine as 
\begin{equation}
\label[prob]{eq:minimium_grad_norm}
    \min_{g \in \partial_{\delta} f(x)} F(g) \coloneqq \frac{1}{2} \norm{g}_{2}^2.
\end{equation} 
The problem in \Cref{eq:minimium_grad_norm} is the minimization of a smooth, strongly convex function $F$ over the convex set $\partial_{\delta} f(x)$ and is therefore naturally amenable to the Frank-Wolfe algorithm. At  iterate $g_{k-1}$, Frank-Wolfe  computes a linear minimizer $s_k^\star$ and sets $g_k$ to be a convex combination of $s_k^\star$ and $g_{k-1}$: \begin{equation}\label[procedure]{eq:fw-iterates}\begin{aligned} s_k^{\star} &\in \argmin_{s\in\partial_{\delta} f(x)}\langle s, \nabla F(g_{k-1})\rangle\\ g_k &= (1-\beta_k)g_{k-1} + \beta_k s_k^{\star}, \,\text{ where } \beta_k\in (0, 1].\end{aligned}\tag{Frank-Wolfe}\end{equation} Since  $\nabla F(g_{k-1}) = g_{k-1}$, \Cref{eq:fw-iterates} asks for a Goldstein subgradient that is most opposed to the current candidate $g_{k-1}$; appropriately combining such a vector with $g_{k-1}$  drives down the norm. 

However, \Cref{eq:fw-iterates} crucially requires access to a linear minimization oracle over the constraint set. In our case, the set $\partial_{\delta} f(x)$ is not explicitly known, thereby making the construction of $s_k^\star$ the primary technical obstacle to making the above idea work. 
Our key observation is that the randomized gradient sampling procedure provided by \citet{zhang2020complexity} furnishes precisely this missing information. In this construction, the Clarke subgradients are chosen to satisfy \Cref{{eq:dd-gsg}} in the direction $\widehat{g}_{k-1}$. Namely, when stepping in the direction of the current $-g_{k-1}$ does not yield sufficient function value decrease, the averaged interpolated subgradient along the attempted step \[\bar u_k \coloneqq \frac{1}{\delta}\int_{0}^\delta f^\prime(x - \tau \, \widehat{g}_{k-1}) \, d\tau \in \partial_{\delta} f(x)\] 
satisfies the following Frank-Wolfe-type gap  inequality:
\begin{equation}
 F(g_{k-1})-F(g^{\star})\leq \inner{g_{k-1}-\bar u_k}{\grad F(g_{k-1})},\tag{Gap Inequality}\label{eq:FW-gap-def}
\end{equation} where $g^\star$ is the minimizer of \Cref{eq:minimium_grad_norm}. Thus, although $\bar u_k$ is not necessarily the linear minimizer $s_k^\star$ in \Cref{eq:fw-iterates}, it suffices for the Frank-Wolfe analysis. We obtain an unbiased estimator of $\bar u_k$ by sampling uniformly along the attempted step (as in  the  sampling procedure of \citet{zhang2020complexity}). 

This Frank-Wolfe viewpoint is where we derive parameter-freeness from. Prior methods (e.g., \cite{zhang2020complexity, tian2022finite}) require the Lipschitz constant $M$ to choose $\beta_k$. In contrast, the Frank-Wolfe formulation lets us use the classical schedule of $\beta_k = O(1/k)$, independent of $M$. 

\subsection{Our algorithms under a nonstandard oracle}\label{sec:infw}
Building on the above Frank-Wolfe perspective, we now present \infw (``Interpolated Normalized Frank-Wolfe'', displayed in \Cref{alg:infw_outer}) and its subroutine, \mninfw (\Cref{{alg:paramfree_INGD}}).
\mninfw either finds a $(\delta, \varepsilon)$-stationarity certificate at a given point or returns a sufficient-descent step; the outer method \infw then invokes it in the descent framework of \Cref{eq:goldstein-descent-conceptual-alg}. 

We present our first-order algorithm in \Cref{sec:perb_INGD}. However, to keep the presentation simple, in this section, we assume that $f$ is directionally differentiable everywhere and that we have access to the following nonstandard oracle $\nonstdoracle$ (as defined in \cite{zhang2020complexity}) given a point $x\in \mathbb{R}^d$ and  direction $u\in \mathbb{R}^d$: \[ \nonstdoracle(x, u):=(f(x), \nonstdgrad(x,u)),\text{ such that } \nonstdgrad(x,u) \in \partial f(x) \text{ with } \inner{\nonstdgrad(x,u)}{u}=\ddf (x;u) \numberthis\label{eq:nonstandard-oracle-def}\] 

\begin{algorithm}[!t]
\caption{\protect\label{alg:paramfree_INGD} \mninfw($x$,  $\varepsilon$, $\delta$)}
\begin{algorithmic}[1]
  \Require $x \in \R^d$, $\varepsilon > 0$, $\delta>0$ 
  \Ensure $(x^+,g^+)$ where either $g^+$ is a $(\delta,\varepsilon)$-certificate for $x^+$ or $f(x)-f(x^+)\geq \frac{\delta}{2} \norm{g^+}$
  \State Choose any fixed unit vector $v_0$, and set $g_{0} \coloneqq \nonstdgrad(x, v_0)$, and $k\coloneqq1$
  \For{$k=1,2,3,\ldots$}
    \If{$\norm{g_{k-1}}\le \varepsilon$}
      \Return $(x, g_{k-1})$ \Comment{Stationary certificate found}
    \EndIf
    \State Set $y_k\coloneqq x-\delta\, \widehat{g}_{k-1}$, where $\widehat{g}_{k-1} \coloneqq \frac{g_{k-1}}{\|g_{k-1}\|}$
    \If{$f(x)- f(y_k) \ge \frac{\delta}{2}\norm{g_{k-1}}$} \label{line:infw-if}
      \Return $(y_k, g_{k-1})$ \Comment{Descent condition met}
    \EndIf
    \parState{Sample $\widetilde{y}_k$ uniformly at random from the segment $[x,\,\,y_k]$ \label{line:infw-sample-y}}
    \parState{Compute $u_k=\nonstdgrad(\widetilde{y}_k,\widehat{g}_{k-1})$ cf. \Cref{eq:nonstandard-oracle-def} \label{line:infw-invoke-nonstandard-oracle}}
    \parState{Set $g_k \coloneqq (1-\beta_k)g_{k-1} + \beta_k u_k$, where $\beta_k \coloneqq\frac{4}{k+3}$ \label{line:beta_k_infw}}
\EndFor
\end{algorithmic}
\end{algorithm}

\begin{algorithm}[h]
  \caption{\protect\label{alg:infw_outer} \infw($x$,  $\varepsilon$, $\delta$)}
  \begin{algorithmic}[1]
    \Require \(x_0\in\R^d\), $\varepsilon>0$, $\delta>0$
    \Ensure \((x_t,g_t)\) where $x_t$ is \((\delta,\varepsilon)\)-Goldstein stationary
    \For{$t=1, 2, 3, \ldots,$} 
      \State \((x_{t},g_{t})\leftarrow \mninfw(x_{t-1}, \varepsilon, \delta)\)
      \If{$\norm{g_{t}}\leq \varepsilon$}
        \Return $(x_{t},g_{t})$
      \EndIf
    \EndFor
  \end{algorithmic}
\end{algorithm}

\looseness=-1The analysis of \infw proceeds in three steps. First, via the Frank-Wolfe perspective, we show that, in every non-terminal iteration of \mninfw, the potential $F(g)=\frac{1}{2}\normsq{g}$ satisfies a one-step recursion with martingale noise (\Cref{{lem:ingd_recursive_bound}}). Second, we telescope this recursion with suitable weights to bound the iteration complexity of \mninfw (\Cref{{lem:mninfw-convergence-inexp}}). Finally, combining this inner-loop bound with the descent  from each nonstationary call yields the total oracle complexity (\Cref{{thm:ingd}}).

\begin{restatable}{lem}{contbdd} \label{lem:ingd_recursive_bound}
Let $f:\R^d\to\R$ be $M$-Lipschitz, and consider a non-terminal iteration $k$ in one run of \mninfw
(\Cref{alg:paramfree_INGD}) on $f$. With the quantities $g_k$, $y_k$, and $u_k$  generated by \mninfw, define
\begin{equation}\label{eq:martingale-noise}
\bar{u}_k \coloneqq \E_{\widetilde{y}_k\stackrel{\rm unif}{\sim} [x,y_k]}
\nonstdgrad(\widetilde{y}_k,\widehat{g}_{k-1}),
\qquad
\Delta_{u_k}\coloneqq u_k-\bar{u}_k.
\end{equation} Let $F:\R^d\to\R$ be defined as $F(z):=\frac{1}{2}\|z\|^2$. Then  the following Frank-Wolfe-type one-step recursion holds (where $\beta_k$ is as defined in \Cref{line:beta_k_infw} of \mninfw): 
\begin{align}\label[ineq]{eq:one-step-recursion-fw}
F(g_{k}) \le (1-\beta_{k})F(g_{k-1})+\beta_{k} \langle g_{k-1}, \Delta_{u_k} \rangle + 2M^{2}\beta_k^{2}. 
\end{align}
\end{restatable}

\begin{proof} 
We first  provide a Frank-Wolfe-type gap inequality induced by the failed descent check in \Cref{line:infw-if} of \mninfw. Plugging in the definitions of $\bar u_k$ and   $\nonstdoracle$ from \Cref{eq:nonstandard-oracle-def} gives 
\begin{align*}
    \inner{g_{k-1}}{g_{k-1} - \bar{u}_{k}}
    &=\normsq{g_{k-1}}-\tfrac{\norm{g_{k-1}}}{\delta}\int_{\tau=0}^{\delta}\inner{\nonstdgrad(x-\tau\widehat{g}_{k-1},\widehat{g}_{k-1})}{\widehat{g}_{k-1}}d\tau \\
	&=\normsq{g_{k-1}}-\tfrac{\norm{g_{k-1}}}{\delta}[f(x)-f(y_{k})] 
    \,\geq\, \tfrac{1}{2}\normsq{g_{k-1}} = F(g_{k-1}),\numberthis\label[ineq]{eq:rndsmp-satisfies-fw-gap}
\end{align*}
where the inequality is because $f(x)-f(y_k)\le \frac{\delta}{2}\norm{g_{k-1}}$ (since \mninfw has not yet terminated). We now apply the smoothness of $F(g)=\frac{1}{2}\normsq{g}$ and the update rule for $g_k$:
\begin{align*}
    F(g_{k}) &\le F(g_{k-1}) + \langle \nabla F(g_{k-1}), g_k - g_{k-1} \rangle + \tfrac{1}{2}\norm{g_k - g_{k-1}}^{2} \\
    &= F(g_{k-1}) + \beta_k\langle g_{k-1}, u_{k} - g_{k-1} \rangle + \tfrac{\beta_{k}^{2}}{2} \norm{u_{k} - g_{k-1}}^2 \\
    &\le F(g_{k-1}) + \beta_k \langle g_{k-1}, \bar{u}_k + \Delta_{u_k} - g_{k-1} \rangle + 2M^{2}\beta_k^{2} \\
    &\le (1-\beta_k) F(g_{k-1}) +\beta_k \inner{g_{k-1}}{\Delta_{u_k}} + 2M^2\beta_k^2.
\end{align*}
Here the third line uses $\norm{u_k-g_{k-1}}\le 2M$, and the last line uses \Cref{{eq:rndsmp-satisfies-fw-gap}}.
\end{proof}
Choosing appropriate weights for the above recursion yields the following guarantee on \mninfw. 

\begin{lem}\label{lem:mninfw-convergence-inexp}
Under the same setting as \Cref{lem:ingd_recursive_bound}, let $\tau$ denote the iteration at which \mninfw  (\Cref{{alg:paramfree_INGD}}) terminates. For any event $E$, let $\mathbf{1}_E$ denote its indicator, equalling one  if $E$ occurs, and zero otherwise. 
Then, for every $k\ge 1$, it holds that
\[
\E[ \mathbf{1}_{\{k<\tau\}} \normsq{g_k}] \le \mathcal{O}\big(\tfrac{M^2}{k}\big).
\]
\end{lem}
\begin{proof}
Let $F(z):=\frac{1}{2}\|z\|^2$ and $P_s:= F(g_s)\mathbf{1}_{\{s<\tau\}}$. By definition of $\tau$, the iteration $s$ is non-terminal exactly on the event $\left\{s < \tau\right\}$. On this event, \Cref{{eq:one-step-recursion-fw}} applies and gives:  
$$
P_{s}\leq(1-\beta_{s})P_{s-1}+\beta_{s}\inner{\mathbf{1}_{\{s<\tau\}}g_{s-1}}{\Delta_{u_{s}}}+2M^{2}\beta_{s}^{2}\mathbf{1}_{\{s<\tau\}},
$$
Let $\omega_s\coloneqq s(s+3)$. Multiplying the above recursion by $\omega_s$, using $\omega_s(1-\beta_s)\le \omega_{s-1}$ for $s\ge 2$ and $\omega_1(1-\beta_1)=0$, taking expectation throughout, using $\E[\inner{\mathbf{1}_{\{s<\tau\}}g_{s-1}}{\Delta_{u_{s}}}]=0$ (since both $\mathbf{1}_{s<\tau}$ and $g_{s-1}$ are determined before sampling $u_s$, while $\Delta_{u_s}$ has conditional mean zero given this history on $\left\{s<\tau\right\}$), and summing from $s=1$ to $k$ gives the following, which yields the claim after dividing throughout by $\omega_k=k(k+3)$: 
\[
\omega_k\E[P_k]\le 2M^2\sum_{s=1}^k\omega_s\beta_s^2
=32M^2\sum_{s=1}^k\frac{s}{s+3}
\le 32M^2 k.
\qedhere
\]\end{proof}
\looseness=-1\Cref{{lem:mninfw-convergence-inexp}} gives an $O(M^2/k)$ bound on the expected squared norm of the iterate using a weighted telescoping argument for our $M$-free schedule $\beta_k = \frac{4}{k+3}$; this is in contrast to the $M$-dependent weights used by Zhang et al~\cite{zhang2020complexity}.  \Cref{{lem:ingd_grad_norm_bdd}} improves this to an $\widetilde{O}(M^2/\varepsilon^2)$ high-probability iteration bound for \mninfw,  matching that of \mningd in \cite{davis2022gradient}, up to logarithmic factors. Since every nonstationary call to \mninfw returns a descent step of magnitude $\Omega(\varepsilon\delta)$, this gives the  total oracle complexity bound for \infw as claimed in \Cref{{thm:ingd}}; its proof is deferred to \Cref{{appsec:infw_con}}.

\begin{thm}
\label{thm:ingd}
Let $f:\mathbb{R}^{d}\to\mathbb{R}$ be $M$-Lipschitz, directionally differentiable, and bounded below. Fix stationarity parameters $\delta>0$ and $\varepsilon\in (0,  M]$, failure probability $\gamma\in(0,\tfrac{1}{2}]$, and an initial point $x_0\in\mathbb{R}^d$. Let $\Delta\geq \max\left\{f(x_0)-\inf_x f(x),\, 2\delta\varepsilon\right\}$. Then, with probability at least $1-\gamma$, \infw (\Cref{alg:infw_outer}) finds a $(\delta,\varepsilon)$-stationary point of $f$ within 
\begin{equation*}
  O\left(\frac{\Delta}{\varepsilon\delta}\cdot\frac{M^{2}\log(\Delta/(\gamma\delta\varepsilon))}{\varepsilon^{2}}\right) \text{ calls to the oracle $\nonstdoracle$ in \Cref{eq:nonstandard-oracle-def}.}
\end{equation*}
\end{thm}

\section{A parameter-free first-order algorithm}\label{sec:perb_INGD}
\begin{algorithm}[!t]
\caption{\protect\label{alg:paramfree_pertINGD} \mnperturbedfw $(x, \varepsilon, \delta)$
}
\begin{algorithmic}[1]
  \Require $x\in\R^d, \varepsilon > 0 $, $\delta>0$ 
  \Ensure $(x^+,g^+)$ where either $g^+$ is a $(\delta,\epsilon)$ certificate for $x^+$ or $f(x)-f(x^+)\geq  \frac{\delta}{2} \norm{g^+}$
  \State Sample $\widetilde{x}_0$ uniformly from $B_{\delta}(x)$, and set $g_0 = \nabla f(\widetilde{x}_0)$ 
  \For{$k =1,2,3,\ldots$}
    \If{$\norm{g_{k-1}}\le \varepsilon$} \Return  $(x,g_{k-1})$ \EndIf
    \State Set $y_k = x - \delta \widehat{g}_{k-1}$ with $\widehat{g}_{k-1} : = \tfrac{g_{k-1}}{\norm{g_{k-1}}}$
     \If{$f(x) - f(y_{k}) \ge \frac{\delta}{2}\norm{g_{k-1}}$} \Return $(y_k,g_{k-1})$ \EndIf \label{line:FOalg-termination-by-descent}
    \parState{Choose any $r_k$ satisfying $0<r_k< \norm{g_{k-1}}\cdot \frac{\eta_k}{4} $, for $\eta_k = \frac{4}{k+3}$\label{line:pertINFW-radius}}  
    \State Sample $\zeta_k$ uniformly from $B_{r_k}(g_{k-1})$ \label{line:pertINFW-zeta}
    \State Set $z_k = x - \delta \widehat{\zeta}_k$ with $\widehat{\zeta}_k \coloneqq \frac{\zeta_k}{\norm{\zeta_k}}$
    \parState{Compute $ \gradf(\widetilde{\zeta}_k)$ where $\widetilde{\zeta}_k$ is sampled uniformly at random from the segment $[x,\,z_k]$ }\label{line:pertINFW-gradAtZeta}
    \State Set $g_k = (1-\beta_k)g_{k-1} + \beta_k  \gradf(\widetilde{\zeta}_k)$, with $\beta_k = \frac{4}{k+3}$
  \EndFor
\end{algorithmic}
\end{algorithm}
In this section, we extend our \mninfw (\Cref{alg:paramfree_INGD}) to \mnperturbedfw (\Cref{alg:paramfree_pertINGD}), which uses only  standard first-order oracle calls. 
To this end, we note that, at its core,  \mninfw requires a Clarke subgradient that agrees with
the directional derivative to establish a relationship with the change in function value going from the current iterate to the candidate new iterate (see \Cref{{eq:nonstandard-oracle-def}}). To obtain the corresponding first-order information using the standard first-order oracle, we leverage a key insight from \cite{burke2005robust,burke2020gradient,davis2022gradient}: at a differentiable point, the gradient agrees with all directional derivatives. Since Rademacher's theorem implies that a Lipschitz continuous function is differentiable almost everywhere, we can introduce a random perturbation to the evaluation point so that we may jump to a point of differentiability and obtain such a gradient.

\looseness=-1To implement this idea, we must specify the magnitude of the random perturbation. In \cite{davis2022gradient}, this is $O\left(\frac{1}{M}\right)$, which is what  makes their algorithm parameter-dependent. The Frank-Wolfe perspective circumvents this issue by letting us set the perturbation magnitude $\eta_k$ to match the parameter-free convex combination weight of $O\left(\frac{1}{k}\right)$ (see \Cref{line:pertINFW-radius} of \mnperturbedfw), where $k$ is the iteration counter. 

For the analysis, such a random perturbation contributes only an additional
$O(M^2\beta_k^2)$ term to the Frank-Wolfe-type recursion. Consequently, \Cref{{lem:perturb_ingd_recursive_bound}} (proved in \Cref{{appsec:perinfw_con}})
recovers the same one-step inequality as \Cref{{lem:ingd_recursive_bound}}, up to
a change in the numerical constant, and the remainder of the proof proceeds as in
the nonstandard-oracle setting.

\begin{restatable}{lem}{perturbedfwrecursion}
  \label{lem:perturb_ingd_recursive_bound} Let $f:\R^d\to\R$ be $M$-Lipschitz, and let $\{(g_k,z_k,\beta_k)\}$  be generated by \mnperturbedfw (\Cref{alg:paramfree_pertINGD}). Let $\Delta_{u_k}\coloneqq \nabla f(\widetilde{\zeta}_k)-\E_{\widetilde{\zeta}_k\stackrel{\mathrm{unif}}{\sim}[x,z_k]}[ \nabla f(\widetilde{\zeta}_k)]$ and $F(g)\coloneqq \frac{1}{2}\normsq{g}$. Then, before \mnperturbedfw terminates,  it holds that:
  $$
    F(g_{k}) \le (1-\beta_{k}) F(g_{k-1}) +\beta_{k}  \langle g_{k-1}, \Delta_{u_{k}} \rangle + 4M^{2}\beta_k^{2}.
  $$
\end{restatable}

\begin{thm}\label{thm:perb_ingd}
Let $f:\mathbb{R}^{d}\to\mathbb{R}$ be $M$-Lipschitz and bounded below. Fix stationarity parameters $\varepsilon\in (0, M]$ and $\delta>0$, failure probability $\gamma\in(0,\tfrac{1}{2}]$, and an initial point $x_0\in\mathbb{R}^d$. Let $\Delta\geq \max\left\{f(x_0)-\inf_x f(x), \, 2\delta\varepsilon\right\}$.
   With probability at least $1-\gamma$, running \mnperturbedfw (\Cref{alg:paramfree_pertINGD}) as the inner solver in \infw (\Cref{alg:infw_outer}) finds a $(\delta,\varepsilon)$-stationary point using at most 
  \begin{equation*}
    O\left(\frac{\Delta}{\varepsilon \delta } \cdot \frac{M^{2} \cdot \log (\Delta
      /(\gamma\delta\varepsilon)) }{\varepsilon^{2}}\right)\text{ calls to the first-order oracle $\stdoracle$ in \Cref{{eq:standard-oracle-def}}}.
  \end{equation*}
\end{thm}Using \Cref{lem:perturb_ingd_recursive_bound}, the result follows in a manner similar to the proof of \Cref{thm:ingd}. 

\section{A parameter-free first-order anytime algorithm}\label{sec:section4}
We now turn the fixed-scale guarantee of \Cref{sec:perb_INGD} into an anytime one. 
The main difficulty is that, in Goldstein's descent framework \Cref{{eq:goldstein-descent-conceptual-alg}}, the radius $\delta$ plays two roles: it determines both the locality of the certificate $\partial_\delta f(x)$ and the step length in the descent update. Thus a fixed choice of $\delta$ commits the method to a single scale: small radii give more local certificates but may force small steps, while large radii may enable faster descent but yield coarser stationarity information.

\looseness=-1Following \cite{kong2025lipschitz}, we focus on  certificates of the form
$(\varepsilon,\varepsilon)$, choosing the same scale for  the radius and stationarity tolerance. At an outer iterate $x_t$, the goal is to choose a scale
$\varepsilon_t$ near the boundary between descent and certification. By the
guarantee of \mnperturbedfw in \Cref{sec:perb_INGD}, a call at scale
$\varepsilon_{t,i}$ either returns an
$(\varepsilon_{t,i},\varepsilon_{t,i})$-certificate or produces descent of order
$\varepsilon_{t,i}^2$. Hence a useful scale is one for which
$\varepsilon_{t,i}$  gives descent, while the adjacent scale
$2\varepsilon_{t,i}$  certifies stationarity. If $\nabla f(x_1) = 0$, \Cref{alg:anytime_infw_new} immediately returns the certificate $\mathcal{C}=(x_1, 0, 0, 0)$, which certifies exact Clarke stationarity and hence $(\varepsilon, \varepsilon)$-stationary for every $\varepsilon>0$. Otherwise, \Cref{alg:anytime_infw_new} performs a dyadic search over scales, as we now explain: At inner scale
$\varepsilon_{t,i}$, it compares
\[
(y^-_{t,i},g^-_{t,i})=\mnperturbedfw(x_t, \varepsilon_{t,i}, \varepsilon_{t,i}),
\qquad
(y^+_{t,i},g^+_{t,i})=\mnperturbedfw(x_t, 2\varepsilon_{t,i}, 2\varepsilon_{t,i}).
\]
The lower scale tests whether useful descent is still available, while the larger scale tests whether we have already reached a coarser certificate. The algorithm accepts exactly the boundary case
\[
\|g^-_{t,i}\|>\varepsilon_{t,i}
\quad\text{and}\quad
\|g^+_{t,i}\|\le 2\varepsilon_{t,i};
\]
otherwise, it moves the scale dyadically: if the larger call gives descent, the scale is too small and is doubled; if both certify, the scale is too large and is halved.

\begin{algorithm}[t]
\caption{\protect\label{alg:anytime_infw_new} \texttt{Anytime-INFW}($x$)}
\begin{algorithmic}[1]
  \Require $x_1\in\textrm{dom}(\nabla f)$ 
    \Ensure Upon interruption, return certificate $\certlist = \left(\xbest, \gbest, \varbest, \jbest\right)$,  defined in \Cref{def:certlist}.  
    \Statex \hspace{-2em} \textbf{Notation:} Define $\updatebest(x, g, \rho, j)$: If $\left\{\|g\|\leq \rho \, \text{and}\, \rho<\varbest\right\}$, then update $\certlist = (x, g, \rho, j)$. 
    \Statex \hspace{-2em} \label{line:anytime_init}\textbf{Initialize:} If $\nabla f(x_1)={0}$, \textbf{return} $\certlist=(x_1, 0, 0, 0)$; else, let $\varepsilon_{1, 1} = \|\nabla f(x_1)\|$, $\certlist = \left(x_1,\, \nabla f(x_1),\, \varepsilon_{1, 1},\, 0\right)$, $j=0$. 
  \For{$t=1,2,3,....$}
  \State Set $i=1$ 
  \State Set $(y^-_{t,i},\basegrad_{t, i}) = \mnperturbedfw(x_{t},\epsti, \epsti)$. 
  \State Set $j = j+1$. Call $\updatebest(x_t, \basegradti, \epsti, j)$.
  \While{true}\label{ln:while}
  \State\label{line:before_case_one} Compute $(y^+_{t,i}, \doublegrad_{t, i})= \mnperturbedfw(x_{t}, 2\epsti, 2\epsti)$. \State  Set $j = j+1$. Call $\updatebest(x_t, \doublegradti, 2\epsti, j)$.
  \If{$\left\{\|\doublegradti\|\leq{2\epsti} \quad \text{and} \quad \|\basegradti\|>{\epsti}\right\}$} \Comment{Case 1} \label{line:case1_aa}
  \State Set ${\varepsilon}_{t}={\varepsilon}_{t,i}$, \, $g_{t} = \basegrad_{t, i}$, \, and \textbf{break} while
  \EndIf
  \If{$\left\{\|{\doublegradti}\|>{2\epsti} \quad \text{and} \quad \|{\basegradti}\|>{\epsti}\right\}$} \Comment{Case 2} \label{line:case2_aa}
  \State ${\varepsilon}_{t,i+1} = 2{\varepsilon}_{t,i}$, \, $(y^-_{t, i+1}, \basegrad_{t, i+1}) = (y^+_{t, i}, \doublegradti)$. \label{line:do_case2}
  \EndIf
  \If{$\left\{\|{\doublegradti}\|\leq{2\epsti} \quad \text{and} \quad \|{\basegradti}\|\leq{\epsti}\right\}$} \Comment{Case 3} \label{line:case3_aa}
  \State ${\varepsilon}_{t,i+1} = \frac{1}{2}{\varepsilon}_{t,i}$. 
  Compute $(y^-_{t,i+1},\basegrad_{t, i+1}) \coloneqq \mnperturbedfw(x_t, \varepsilon_{t, i+1}, \varepsilon_{t, i+1})$.  
  \State Set $j = j+1$. Call $\updatebest(x_t, \basegrad_{t, i+1}, \varepsilon_{t, i+1}, j)$. 
  \EndIf
    \If{$\left\{\|{\doublegradti}\|>{2\epsti} \quad \text{and} \quad \|{\basegradti}\|\leq{\epsti}\right\}$} \Comment{Case 4} \label{line:case4_aa}
\State ${\varepsilon}_{t,i+1} = 2{\varepsilon}_{t,i}$, \, $(y^-_{t, i+1}, \basegrad_{t, i+1}) \coloneqq (y^+_{t, i}, \doublegradti)$.\label{line:do_case4} 
  \EndIf
    \State Set $i = i+1 $. 
  \EndWhile
  \State\label{line:final_alg_line_update_x} Set $x_{t+1} = \argmin_{y \in \{y^+_{t,i},y^-_{t,i}\}} f(y)$ and ${\varepsilon}_{t+1, 1}= {\varepsilon}_{t}$
  \EndFor
\end{algorithmic}
\end{algorithm}

The key invariant is the best certificate
$\certlist=(x_{\rm best},g_{\rm best},\varepsilon_{\rm best},j_{\rm best})$, whose radius
$\varepsilon_{\rm best}$ only decreases. 
Fix a target $\varepsilon>0$. Then, before the first time  $\varepsilon_{\rm best}\le\varepsilon$, by definition, any accepted update must have
$2\varepsilon_t>\varepsilon$ 
and decreases the objective by
$\Omega(\varepsilon_t^2)=\Omega(\varepsilon^2)$. Since the total decrease is at most
the initial gap $\Delta$, there are at most $O(\Delta/\varepsilon^2)$ such updates.
All other cases only adjust the dyadic scale for the next accepted update,
contributing to the logarithmic overhead in \Cref{thm:anytime_infw}.

\begin{defn} \label{def:certlist} \anytimefw (\Cref{alg:anytime_infw_new}) maintains the following tuple:  \[\certlist =  \left(\xbest, \gbest, \varbest, \jbest\right),\numberthis\label{eq:certlist}\] 
such that $\gbest\in \partial_{\varbest}f(\xbest)$ and $\|\gbest\|\leq\varbest$, with $\varbest$ being the smallest such bound found so far by \anytimefw and $\jbest$  the  $\mnperturbedfw$ call number at which $\varbest$ was found. For  the analysis, we define $\varbest^{(j)}$ as the value of $\varbest$ after the first $j$ calls to $\mnperturbedfw$. 
\end{defn}
Maintaining \(\mathcal C\) requires only \(O(d)\) memory, since we store the aggregate vector rather than its full convex decomposition. 
We provide the following guarantee, which we prove in \Cref{{appsec:anytime}}.

\begin{restatable}{thm}{anytimethm}
\leavevmode\phantomsection\label{thm:anytime_infw} Let $f:\R^d\to\R$ be  $M$-Lipschitz and bounded below.  Suppose we run \anytimefw (\Cref{alg:anytime_infw_new}) from an initial iterate $x_1\in\dom(\nabla f)$. Fix $\varepsilon\in (0, M]$, failure probability $\gamma\in (0, \tfrac{1}{2}]$, 
and let  $\Delta\geq \max\left\{f(x_{1}) - \inf_x f(x), \, 2\varepsilon^2\right\}$. Let $\varbest^{(j)}$ be as in \Cref{def:certlist}. Let 
 \[\stoptimeanytimemninfw(\varepsilon)\coloneqq\inf\{j\geq0: \varbest^{(j)} \leq \varepsilon\}\numberthis\label{eq:mninfw_calls_before_eps}\] be the number of calls to $\mnperturbedfw$  for \anytimefw to find 
an $(\varepsilon, \varepsilon)$-stationarity certificate. 
Let $\anytimeinfwcallslogfactor = 
\log\left(\frac{M\Delta}{\varepsilon^3}\right)$ 
and $\anytimeoraclecallslogfactor = \lceil \frac{c\Delta}{\varepsilon^2}\anytimeinfwcallslogfactor\rceil$ for a sufficiently large absolute constant $c>0$. Then, almost surely, 
 $\stoptimeanytimemninfw(\varepsilon)\leq \anytimeoraclecallslogfactor$.
 In particular, with probability at least $1-\gamma$, 
\anytimefw finds an $(\varepsilon, \varepsilon)$-stationarity certificate in  
\[O\left(\frac{M^2\Delta}{\varepsilon^4} \log\left(\frac{\anytimeoraclecallslogfactor}{\gamma}\right)\right) \text{ calls to the oracle $\stdoracle$ in \Cref{eq:standard-oracle-def}}.\] 
\end{restatable}

\section{Experiments}\label{sec:anytime_exp}
\begin{figure}[!t]
    \centering
    \includegraphics[width=0.99\linewidth]{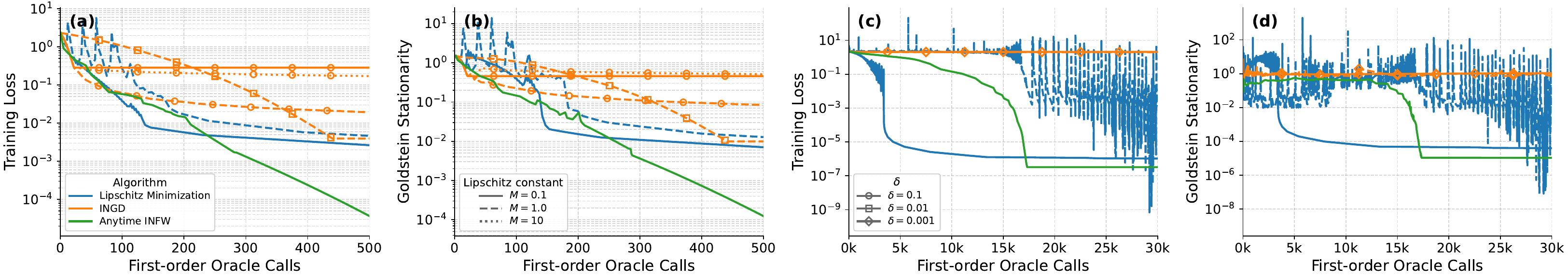}
\captionsetup{font=small}
    \caption{Fixed-batch training on MNIST and CIFAR-10. Panels (a)-(b) train a two-layer MLP on MNIST; (c)-(d) train ResNet-20 on CIFAR-10. We compare training loss and Goldstein stationarity as a function of first-order oracle calls; stationarity is measured by the $\ell_2$ norm of the output of $\mnperturbedfw$.}
    \label{fig:mnist}
\end{figure}

We evaluate \anytimefw (\Cref{alg:anytime_infw_new}) on image classification
tasks and compare it with two algorithms for Goldstein stationarity: ``$\ingd$'' by \citet{zhang2020complexity} and ``Lipschitz Minimization'' by \citet{kong2025lipschitz}. We use fixed
minibatches so that first-order oracle calls correspond to full-batch gradient
evaluations. To track progress towards  Goldstein stationarity, we report both the
training loss and the norm of the certificate returned by \mnperturbedfw.

On MNIST, we train a two-layer MLP on a fixed minibatch of 256 samples \citep{lecun-98h}. As shown
in \Cref{fig:mnist}~(a)-(b), \anytimefw consistently improves both training loss and
Goldstein stationarity relative to the tested \ingd variants. The improvement in
stationarity is roughly two orders of magnitude across the tested fixed-scale
configurations, suggesting that the fixed choice of $\delta$ in \ingd can be a significant empirical bottleneck.

We next train ResNet-20 on a fixed minibatch of 1024 CIFAR-10 samples~\cite{krizhevsky2009learning}. As shown
in \Cref{fig:mnist}~(c)-(d), \anytimefw again outperforms the tested \ingd variants
without manual parameter tuning. Its trajectory lies between the two tested
``Lipschitz Minimization'' configurations, corresponding to a well-tuned value
($M=0.1$) and a less favorable value ($M=1.0$).

Taken together, these experiments  illustrate the practical benefits of
adaptive scale selection and parameter-freeness in \anytimefw. Our code is available at \href{https://github.com/Tsedao/INFW\_public}{https://github.com/Tsedao/INFW\_public}. 

\section*{Acknowledgements}
We are very grateful to all the reviewers for their careful reading of our paper and constructive feedback.  We used ChatGPT for verifying our proofs.

\clearpage
\printbibliography

@article{rademacher1919partielle,
  title={{\"U}ber partielle und totale differenzierbarkeit von Funktionen mehrerer Variabeln und {\"u}ber die Transformation der Doppelintegrale},
  author={Rademacher, Hans},
  journal={Mathematische Annalen},
  volume={79},
  number={4},
  pages={340--359},
  year={1919},
  publisher={Springer}
}

@inproceedings{zhang2025anytime,
  title={Anytime Acceleration of Gradient Descent},
  author={Zhang, Zihan and Lee, Jason and Du, Simon and Chen, Yuxin},
  booktitle={The Thirty Eighth Annual Conference on Learning Theory},
  pages={5991--6013},
  year={2025},
  organization={PMLR}
}

@inproceedings{orabona2015scale,
  title={Scale-free algorithms for online linear optimization},
  author={Orabona, Francesco and P{\'a}l, D{\'a}vid},
  booktitle={International Conference on Algorithmic Learning Theory},
  pages={287--301},
  year={2015},
  organization={Springer}
}

@article{sarkar2025optimal,
  title={Optimal Anytime Algorithms for Online Convex Optimization with Adversarial Constraints},
  author={Sarkar, Dhruv and Sinha, Abhishek},
  journal={arXiv preprint arXiv:2510.22579},
  year={2025}
}

@article{benaim2005stochastic,
  title={Stochastic approximations and differential inclusions},
  author={Benaim, Michel and Hofbauer, Josef and Sorin, Sylvain},
  journal={SIAM Journal on Control and Optimization},
  volume={44},
  number={1},
  pages={328--348},
  year={2005},
  publisher={SIAM}
}

@article{orabona2014simultaneous,
  title={Simultaneous model selection and optimization through parameter-free stochastic learning},
  author={Orabona, Francesco},
  journal={Advances in Neural Information Processing Systems},
  volume={27},
  year={2014}
}

@article{orvieto2022dynamics,
  title={Dynamics of sgd with stochastic polyak stepsizes: Truly adaptive variants and convergence to exact solution},
  author={Orvieto, Antonio and Lacoste-Julien, Simon and Loizou, Nicolas},
  journal={Advances in Neural Information Processing Systems},
  volume={35},
  pages={26943--26954},
  year={2022}
}

@inproceedings{loizou2021stochastic,
  title={Stochastic polyak step-size for sgd: An adaptive learning rate for fast convergence},
  author={Loizou, Nicolas and Vaswani, Sharan and Laradji, Issam Hadj and Lacoste-Julien, Simon},
  booktitle={International Conference on Artificial Intelligence and Statistics},
  pages={1306--1314},
  year={2021},
  organization={PMLR}
}

@article{duchi2018stochastic,
  title={Stochastic methods for composite and weakly convex optimization problems},
  author={Duchi, John C and Ruan, Feng},
  journal={SIAM Journal on Optimization},
  volume={28},
  number={4},
  pages={3229--3259},
  year={2018},
  publisher={SIAM}
}

@article{kong2025lipschitz,
  title={Lipschitz minimization and the Goldstein modulus},
  author={Kong, Siyu and Lewis, Adrian S},
  journal={Mathematical Programming},
  pages={1--30},
  year={2025},
  publisher={Springer}
}

@article{davis2022nearly,
  title={A nearly linearly convergent first-order method for nonsmooth functions with quadratic growth},
  author={Davis, Damek and Jiang, Liwei},
  journal={arXiv preprint arXiv:2205.00064},
  year={2022}
}

@article{cutkosky2019anytime,
  title={Anytime online-to-batch conversions, optimism, and acceleration},
  author={Cutkosky, Ashok},
  journal={arXiv preprint arXiv:1903.00974},
  year={2019}
}

@inproceedings{cutkosky2023optimal,
  title={Optimal stochastic non-smooth non-convex optimization through online-to-non-convex conversion},
  author={Cutkosky, Ashok and Mehta, Harsh and Orabona, Francesco},
  booktitle={International Conference on Machine Learning},
  pages={6643--6670},
  year={2023},
  organization={PMLR}
}

@article{krizhevsky2009learning,
  title={Learning multiple layers of features from tiny images},
  author={Krizhevsky, Alex and Hinton, Geoffrey and others},
  year={2009},
  publisher={Toronto, ON, Canada}
}

@article{bolte2021conservative,
  title={Conservative set valued fields, automatic differentiation, stochastic gradient methods and deep learning},
  author={Bolte, J{\'e}r{\^o}me and Pauwels, Edouard},
  journal={Mathematical Programming},
  volume={188},
  number={1},
  pages={19--51},
  year={2021},
  publisher={Springer}
}

@article{kornowski2022oracle,
  title={Oracle complexity in nonsmooth nonconvex optimization},
  author={Kornowski, Guy and Shamir, Ohad},
  journal={Journal of Machine Learning Research},
  volume={23},
  number={314},
  pages={1--44},
  year={2022}
}

@article{davis2019stochastic,
  title={Stochastic model-based minimization of weakly convex functions},
  author={Davis, Damek and Drusvyatskiy, Dmitriy},
  journal={SIAM Journal on Optimization},
  volume={29},
  number={1},
  pages={207--239},
  year={2019},
  publisher={SIAM}
}

@article{khaled2023dowg,
  title={Dowg unleashed: An efficient universal parameter-free gradient descent method},
  author={Khaled, Ahmed and Mishchenko, Konstantin and Jin, Chi},
  journal={Advances in Neural Information Processing Systems},
  volume={36},
  pages={6748--6769},
  year={2023}
}

@article{lecun-98h,
  author = {{Le Cun}, Yann and Bottou, L\'{e}on and Bengio, Yoshua and Haffner, Patrick},
  title = {Gradient Based Learning Applied to Document Recognition},
  journal = {Proceedings of IEEE},
  volume = {86},
  number = {11},
  pages = {2278-2324},
  year = {1998}
}

@article{kiwiel2007convergence,
  title={Convergence of the gradient sampling algorithm for nonsmooth nonconvex optimization},
  author={Kiwiel, Krzysztof C},
  journal={SIAM Journal on Optimization},
  volume={18},
  number={2},
  pages={379--388},
  year={2007},
  publisher={SIAM}
}

@incollection{burke2020gradient,
  title={Gradient sampling methods for nonsmooth optimization},
  author={Burke, James V and Curtis, Frank E and Lewis, Adrian S and Overton, Michael L and Sim{\~o}es, Lucas EA},
  booktitle={Numerical Nonsmooth Optimization},
  pages={201--225},
  year={2020},
  publisher={Springer}
}

@article{fang2018spider,
  title={Spider: Near-optimal non-convex optimization via stochastic path-integrated differential estimator},
  author={Fang, Cong and Li, Chris Junchi and Lin, Zhouchen and Zhang, Tong},
  journal={Advances in Neural Information Processing Systems},
  volume={31},
  year={2018}
}

@article{carmon2018accelerated,
  title={Accelerated methods for nonconvex optimization},
  author={Carmon, Yair and Duchi, John C and Hinder, Oliver and Sidford, Aaron},
  journal={SIAM Journal on Optimization},
  volume={28},
  number={2},
  pages={1751--1772},
  year={2018},
  publisher={SIAM}
}

@article{zhou2018stochastic,
  title={Stochastic nested variance reduction for nonconvex optimization},
  author={Zhou, Dongruo and Xu, Pan and Gu, Quanquan},
  journal={Advances in Neural Information Processing Systems},
  volume={31},
  year={2018}
}

@inproceedings{jin2017escape,
  title={How to escape saddle points efficiently},
  author={Jin, Chi and Ge, Rong and Netrapalli, Praneeth and Kakade, Sham M and Jordan, Michael I},
  booktitle={International Conference on Machine Learning},
  pages={1724--1732},
  year={2017},
  organization={PMLR}
}

@article{davis2018subgradient,
  title={Subgradient methods for sharp weakly convex functions},
  author={Davis, Damek and Drusvyatskiy, Dmitriy and MacPhee, Kellie J and Paquette, Courtney},
  journal={Journal of Optimization Theory and Applications},
  volume={179},
  number={3},
  pages={962--982},
  year={2018},
  publisher={Springer}
}

@article{allen2018make,
  title={How to make the gradients small stochastically: Even faster convex and nonconvex sgd},
  author={Allen-Zhu, Zeyuan},
  journal={Advances in Neural Information Processing Systems},
  volume={31},
  year={2018}
}

@inproceedings{reddi2016stochastic,
  title={Stochastic variance reduction for nonconvex optimization},
  author={Reddi, Sashank J and Hefny, Ahmed and Sra, Suvrit and Poczos, Barnabas and Smola, Alex},
  booktitle={International conference on machine learning},
  pages={314--323},
  year={2016},
  organization={PMLR}
}

@article{nemirovskij1983problem,
  title={Problem complexity and method efficiency in optimization},
  author={Nemirovskij, Arkadij Semenovi{\v{c}} and Yudin, David Borisovich},
  year={1983},
  publisher={Wiley-Interscience}
}

@article{shamir2020can,
  title={Can we find near-approximately-stationary points of nonsmooth nonconvex functions?},
  author={Shamir, Ohad},
  journal={arXiv preprint arXiv:2002.11962},
  year={2020}
}

@article{burke2005robust,
  title={A robust gradient sampling algorithm for nonsmooth, nonconvex optimization},
  author={Burke, James V and Lewis, Adrian S and Overton, Michael L},
  journal={SIAM Journal on Optimization},
  volume={15},
  number={3},
  pages={751--779},
  year={2005},
  publisher={SIAM}
}

@inproceedings{harvey2019tight,
  title={Tight analyses for non-smooth stochastic gradient descent},
  author={Harvey, Nicholas JA and Liaw, Christopher and Plan, Yaniv and Randhawa, Sikander},
  booktitle={Conference on Learning Theory},
  pages={1579--1613},
  year={2019},
  organization={PMLR}
}

@inproceedings{zhang2020complexity,
  title={Complexity of finding stationary points of nonconvex nonsmooth functions},
  author={Zhang, Jingzhao and Lin, Hongzhou and Jegelka, Stefanie and Sra, Suvrit and Jadbabaie, Ali},
  booktitle={International Conference on Machine Learning},
  pages={11173--11182},
  year={2020},
  organization={PMLR}
}

@article{goldstein1977optimization,
  title={Optimization of Lipschitz continuous functions},
  author={Goldstein, Allen A},
  journal={Mathematical Programming},
  volume={13},
  pages={14--22},
  year={1977},
  publisher={Springer}
}

@article{lan2023optimal,
  title={Optimal and parameter-free gradient minimization methods for convex and nonconvex optimization},
  author={Lan, Guanghui and Ouyang, Yuyuan and Zhang, Zhe},
  journal={Mathematical Programming},
  pages={1--40},
  year={2026},
  publisher={Springer}
}

@book{rockafellar2009variational,
  title={Variational analysis},
  author={Rockafellar, R Tyrrell and Wets, Roger J-B},
  volume={317},
  year={2009},
  publisher={Springer Science \& Business Media}
}

@article{davis2022gradient,
  title={A gradient sampling method with complexity guarantees for Lipschitz functions in high and low dimensions},
  author={Davis, Damek and Drusvyatskiy, Dmitriy and Lee, Yin Tat and Padmanabhan, Swati and Ye, Guanghao},
  journal={Advances in neural information processing systems},
  volume={35},
  pages={6692--6703},
  year={2022}
}

@article{majewski2018analysis,
  title={Analysis of nonsmooth stochastic approximation: the differential inclusion approach},
  author={Majewski, Szymon and Miasojedow, B{\l}a{\.z}ej and Moulines, Eric},
  journal={arXiv preprint arXiv:1805.01916},
  year={2018}
}

@inproceedings{jun2019parameter,
  title={Parameter-free online convex optimization with sub-exponential noise},
  author={Jun, Kwang-Sung and Orabona, Francesco},
  booktitle={Conference on learning theory},
  pages={1802--1823},
  year={2019},
  organization={PMLR}
}

@inproceedings{ivgi2023dog,
  title={Dog is sgd’s best friend: A parameter-free dynamic step size schedule},
  author={Ivgi, Maor and Hinder, Oliver and Carmon, Yair},
  booktitle={International Conference on Machine Learning},
  pages={14465--14499},
  year={2023},
  organization={PMLR}
}

@book{clarke1990optimization,
  title={Optimization and nonsmooth analysis},
  author={Clarke, Frank H},
  year={1990},
  publisher={SIAM}
}

@inproceedings{tian2022finite,
  title={On the finite-time complexity and practical computation of approximate stationarity concepts of lipschitz functions},
  author={Tian, Lai and Zhou, Kaiwen and So, Anthony Man-Cho},
  booktitle={International Conference on Machine Learning},
  pages={21360--21379},
  year={2022},
  organization={PMLR}
}

@article{frank1956algorithm,
  title={An algorithm for quadratic programming},
  author={Frank, Marguerite and Wolfe, Philip},
  journal={Naval research logistics quarterly},
  volume={3},
  number={1-2},
  pages={95--110},
  year={1956},
  publisher={Wiley Subscription Services, Inc., A Wiley Company New York}
}

@article{jiang2024adaptive,
  title={Adaptive SGD with Polyak stepsize and line-search: Robust convergence and variance reduction},
  author={Jiang, Xiaowen and Stich, Sebastian U},
  journal={Advances in Neural Information Processing Systems},
  volume={36},
  year={2024}
}

@inproceedings{defazio2023learning,
  title={Learning-rate-free learning by d-adaptation},
  author={Defazio, Aaron and Mishchenko, Konstantin},
  booktitle={International Conference on Machine Learning},
  pages={7449--7479},
  year={2023},
  organization={PMLR}
}

@misc{orabona2020parameterfree,
  author = {Orabona, Francesco and Cutkosky, Ashok},
  title  = {Parameter-free Online Optimization},
  year   = {2020},
  note   = {Tutorial at the International Conference
            on Machine Learning (ICML)},
  url    = {https://parameterfree.com/icml-tutorial/}
}

@article{daniilidis2020pathological,
  title={Pathological subgradient dynamics},
  author={Daniilidis, Aris and Drusvyatskiy, Dmitriy},
  journal={SIAM Journal on Optimization},
  volume={30},
  number={2},
  pages={1327--1338},
  year={2020},
  publisher={SIAM}
}

@inproceedings{jordan2023deterministic,
  title={Deterministic nonsmooth nonconvex optimization},
  author={Jordan, Michael and Kornowski, Guy and Lin, Tianyi and Shamir, Ohad and Zampetakis, Manolis},
  booktitle={The Thirty Sixth Annual Conference on Learning Theory},
  pages={4570--4597},
  year={2023},
  organization={PMLR}
}

@article{alacaoglu2025towards,
  title={Towards weaker variance assumptions for stochastic optimization},
  author={Alacaoglu, Ahmet and Malitsky, Yura and Wright, Stephen J},
  journal={arXiv preprint arXiv:2504.09951},
  year={2025}
}

@article{grimmer2023goldstein,
  title={Goldstein stationarity in lipschitz constrained optimization},
  author={Grimmer, Benjamin and Jia, Zhichao},
  journal={arXiv preprint arXiv:2310.03690},
  year={2023}
}

@article{lin2022gradient,
  title={Gradient-free methods for deterministic and stochastic nonsmooth nonconvex optimization},
  author={Lin, Tianyi and Zheng, Zeyu and Jordan, Michael},
  journal={Advances in Neural Information Processing Systems},
  volume={35},
  pages={26160--26175},
  year={2022}
}

@article{davis2020stochastic,
  title={Stochastic subgradient method converges on tame functions},
  author={Davis, Damek and Drusvyatskiy, Dmitriy and Kakade, Sham and Lee, Jason D},
  journal={Foundations of computational mathematics},
  volume={20},
  number={1},
  pages={119--154},
  year={2020},
  publisher={Springer}
}

@article{ghadimi2013stochastic,
  title={Stochastic first-and zeroth-order methods for nonconvex stochastic programming},
  author={Ghadimi, Saeed and Lan, Guanghui},
  journal={SIAM Journal on Optimization},
  volume={23},
  number={4},
  pages={2341--2368},
  year={2013},
  publisher={SIAM}
}

@article{diakonikolas2024optimization,
  title={Optimization on a finer scale: Bounded local subgradient variation perspective},
  author={Diakonikolas, Jelena and Guzm{\'a}n, Crist{\'o}bal},
  journal={SIAM Journal on Optimization},
  volume={36},
  number={1},
  pages={152--184},
  year={2026},
  publisher={SIAM}
}

\newpage
\appendix

\section{Organization of the appendix}
We discuss related work in \Cref{appsec:relatedwork}, prove the results for \mninfw (\Cref{alg:paramfree_INGD}) in \Cref{appsec:infw_con}, those pertaining to \mnperturbedfw (\Cref{alg:paramfree_pertINGD}) in \Cref{appsec:perinfw_con}, and those about \anytimefw (\Cref{alg:anytime_infw_new}) in \Cref{appsec:anytime}. 

\section{Related work}\label{appsec:relatedwork}
\paragraph{Nonsmooth nonconvex optimization.}
For general nonsmooth nonconvex Lipschitz objectives, earlier first-order methods primarily provided asymptotic convergence guarantees~\citep{benaim2005stochastic, kiwiel2007convergence, majewski2018analysis, davis2020stochastic, bolte2021conservative}. Moreover, 
one cannot find an approximate Clarke stationary point within a finite number of iterations \citep{zhang2020complexity}, even getting \emph{near} an approximate stationary point
of an arbitrary Lipschitz function is impossible without the number of queries being exponential in the dimension~\cite{shamir2020can, kornowski2022oracle},
and the standard subgradient method also fails to approach a Clarke stationary point of the Lipschitz function in general \citep{daniilidis2020pathological}. In recent work, Zhang et al~\citep{zhang2020complexity} proposed the first algorithm to find a  {$(\delta,\varepsilon)$-stationary} point \citep{goldstein1977optimization} with a dimension-free oracle complexity of $\widetilde{O}(\delta^{-1}\varepsilon^{-3})$. Subsequent works \citep{davis2022gradient,tian2022finite,lin2022gradient, kong2025lipschitz, jordan2023deterministic, grimmer2023goldstein, diakonikolas2024optimization} have extended this line of work to broader settings. 

\paragraph{Structured nonsmooth nonconvex optimization.}
Another line of research in nonsmooth nonconvex optimization has focused on leveraging problem structure. For example, \cite{duchi2018stochastic, davis2019stochastic} study problems involving composite functions of the form $f \circ g$, with $f$  convex and $g$ smooth.   More recently, \cite{davis2022nearly} developed a parameter-free Goldstein-type method with local nearly linear convergence under additional growth and regularity assumptions. The work of \cite{kong2025lipschitz} introduced the Goldstein modulus and related the nearly linear convergence of Goldstein-type methods to a linear-growth property of this modulus near minimizers. However, many of these works impose structural assumptions that may not be universally satisfied.

\paragraph{Parameter-free optimization.}  
Parameter-free algorithms seek to avoid problem-dependent tuning of parameters such as smoothness constants, Lipschitz constants, domain diameters, distances to a solution, or initial optimality gaps. 
This theme appears in several settings, e.g., learning-rate-free or distance-adaptive methods~\cite{ivgi2023dog, defazio2023learning}, connections to online learning~\cite{orabona2014simultaneous, jun2019parameter}, and Polyak-like stepsizes~\cite{loizou2021stochastic, orvieto2022dynamics, jiang2024adaptive}. 
In smooth nonconvex settings, recent work \cite{loizou2021stochastic, lan2023optimal} dispenses with requirements on the knowledge of 
the function's smoothness and the initial optimality gap. These works, however, primarily address convex, smooth, weakly convex, or otherwise structured settings. 
To the best of our knowledge, prior to our work, no finite-time first-order algorithm for finding Goldstein stationary points of general Lipschitz functions avoided both needing and estimating the Lipschitz constant.

\section{Convergence analysis of \infw}
\label{appsec:infw_con}

We first state the high-probability convergence bound for  \mninfw (\Cref{alg:paramfree_INGD}), and then use it to bound the total oracle complexity of \infw (\Cref{alg:infw_outer}). 

\begin{restatable}{lem}{gradnormbdd}
\label{lem:ingd_grad_norm_bdd}
Let $f:\R^d\to\R$ be $M$-Lipschitz and directionally differentiable, and let $\{(u_k,g_k)\}$ be generated by \mninfw (\Cref{alg:paramfree_INGD}) initialized at a point $x$ with parameters $\varepsilon\in (0, 2M]$ and $\delta>0$. For any failure probability $\gamma \in (0,\tfrac{1}{2}]$, \mninfw terminates, with a probability at least $1-\gamma$, within
\begin{equation*}
    \mathcal{O}\left(\frac{M^{2}\log(1/\gamma)}{\varepsilon^{2}}\right) \text{ calls to the nonstandard oracle $\nonstdoracle$ in \Cref{eq:nonstandard-oracle-def}.}
\end{equation*}

\end{restatable}

This is the high-probability counterpart of the in-expectation convergence bound in \Cref{lem:mninfw-convergence-inexp}. Since it is a bit technical, we defer its proof to \Cref{{sec:INFW-convergence-analysis}} and first use it to prove \Cref{thm:ingd}.

\begin{proof}[Proof of \Cref{thm:ingd}] 
Let
\[
    N \coloneqq \left\lceil \frac{2\Delta}{\delta\varepsilon}\right\rceil
    \quad\text{and}\quad
    \gamma' \coloneqq \frac{\gamma}{N}.
\]
Apply \Cref{lem:ingd_grad_norm_bdd} to each of the first $N$ calls to \mninfw (\Cref{alg:paramfree_INGD}) with failure probability $\gamma'$. By a union bound, with probability at least $1-\gamma$, all of these calls terminate within
\[
    K = \mathcal{O}\left(\frac{M^2\log(N/\gamma)}{\varepsilon^2}\right) \text{ calls to the nonstandard oracle $\nonstdoracle$.}
\]

It remains to bound how many such calls can occur before \infw (\Cref{alg:infw_outer}) returns. On the event above, consider any outer iteration $t$ at which \infw has not yet terminated. Then the output $g_t$ of \mninfw satisfies $\norm{g_t}>\varepsilon$; otherwise \infw would have returned a $(\delta,\varepsilon)$-stationarity certificate. Hence this call must have returned a descent update, and the descent check in \Cref{line:infw-if} gives
\[
    f(x_t) \le f(x_{t-1})-\frac{\delta}{2}\norm{g_t}
    \le f(x_{t-1})-\frac{\delta\varepsilon}{2}.
\]
Thus, if \infw failed to terminate in the first $N$ calls, the objective would decrease by more than $\Delta=f(x_0)-\inf_x f(x)$, a contradiction. Therefore, \infw terminates within $N$ calls to \mninfw.

Multiplying the outer-loop bound by the per-call oracle bound gives the claimed bound of
\[
    NK
    =
    \mathcal{O}\left(
        \frac{\Delta}{\delta\varepsilon}
        \cdot
        \frac{M^2\log(N/\gamma)}{\varepsilon^2}
    \right)
    =
    \mathcal{O}\left(
        \frac{\Delta}{\delta\varepsilon}
        \cdot
        \frac{M^2\log(\Delta/(\gamma\delta\varepsilon))}{\varepsilon^2}
    \right).
\]
\end{proof}

\subsection{High-probability complexity bound for \mninfw}\label{sec:INFW-convergence-analysis}

To establish the high-probability complexity bound in \Cref{lem:ingd_grad_norm_bdd}, we need to provide a concentration bound for the martingale series $\{\inner{g_{k-1}}{\Delta_{u_k}}\}$ (see \Cref{eq:martingale-noise}) associated with the randomized gradients. 
To that end, our analysis is built upon the following generalized Freedman inequality. 

\begin{importedthm}[Generalized Freedman Inequality \citep{harvey2019tight}]
\label{thm:freedman}
Let $\{d_{k}, \mathcal{F}_{k}\}_{k=1}^{K}$ be a martingale difference sequence. Suppose that, for $k \in [K]$, $v_{k-1}$ are non-negative $\mathcal{F}_{k-1}$-measurable random variables satisfying $\mathbb{E}[\exp(\lambda d_{k}) | \mathcal{F}_{k-1}] \le \exp \Big( \frac{\lambda^{2}}{2}v_{k-1} \Big)$ for all $\lambda >0$. Let $S_{K}=\sum_{k=1}^{K}d_{k}$ and $V_{K} = \sum_{k=1}^{K}v_{k-1}$. Suppose there exists $\alpha_{1},\dots,\alpha_{K},c \in \mathbb{R}_{\ge 0}$ such that $V_{K} \le \sum_{k=1}^{K}\alpha_{k} d_{k} + c$. Let $\alpha \ge \max_{k \in [K]}\alpha_{k}$. Then
\begin{equation*}
    \Pr[S_{K}\ge x] \le \exp\Big( -\frac{x^{2}}{4\alpha \cdot x +8c } \Big).
\end{equation*}
\end{importedthm}

To apply this inequality, the next lemma relates the error terms in \mninfw to the martingale difference terms in the above theorem. 

\begin{lem}\label{lem:mds_bdd}
Let $f:\R^d\to\R$ be $M$-Lipschitz, and let $\{(u_k,g_k)\}$ be generated by \mninfw (\Cref{alg:paramfree_INGD}). Fix a deterministic horizon $K$ and a failure probability $\gamma\in(0,\tfrac{1}{2}]$. With $\bar{u}_k$ and $\Delta_{u_k}$ defined in \Cref{eq:martingale-noise}, let $\tau$ be the last iteration of \mninfw. Define
\[d_k \coloneqq \mathbf{1}_{\{k<\tau\}}\, k\langle \Delta_{u_k},g_{k-1}\rangle, \qquad S_K\coloneqq \sum_{k=1}^{K}d_k .\]
Then, with probability at least $1-\gamma$, we have
\[S_K\le \mathcal{O}\left(M^{2}K\log(1/\gamma)+M\norm{g_0}\sqrt{\log(1/\gamma)}\right).\]
\end{lem}

\begin{proof}
Let $\mathcal{F}_{k-1}$ denote the history before the random sample in iteration $k$. The event $\{k<\tau\}$ and the vector $g_{k-1}$ are $\mathcal{F}_{k-1}$-measurable. Define
\[
v_{k-1}\coloneqq \mathbf{1}_{\{k<\tau\}}\,4M^2k^2\norm{g_{k-1}}^2,
\qquad
V_K\coloneqq \sum_{k=1}^K v_{k-1}.
\]
On $\{k\ge \tau\}$ we have $d_k=v_{k-1}=0$. On $\{k<\tau\}$, the conditional mean-zero property of $\Delta_{u_k}$ gives $\E[d_k\mid \mathcal{F}_{k-1}]=0$, and Cauchy-Schwarz inequality gives
\[
|d_k|
\le k\norm{\Delta_{u_k}}\norm{g_{k-1}}
\le 2Mk\norm{g_{k-1}}.
\]
Thus Hoeffding's lemma yields
\[
\E[\exp(\lambda d_k)\mid \mathcal{F}_{k-1}]
\le \exp\left(\frac{\lambda^2}{2}v_{k-1}\right)
\qquad\text{for all }\lambda>0.
\]

It remains to verify the self-bounding variance condition in \Cref{thm:freedman}. Let $J$ be the last active iteration within the horizon $K$. If $J=0$, then $S_K=V_K=0$ and the claim is trivial. For $k\le J$, the recursion in \Cref{eq:one-step-recursion-fw} applies. Multiplying it by $w_k\coloneqq(k+1)(k+2)(k+3)$ and summing from $k=1$ to $J$ gives
\[
w_JF(g_J)+\sum_{j=1}^{J-1}(j+2)(j+3)F(g_j)
\le
\sum_{k=1}^{J}w_k\beta_k\langle g_{k-1},\Delta_{u_k}\rangle
+2M^2\sum_{k=1}^{J}w_k\beta_k^2.
\]
Since $F(g)=\frac12\normsq{g}$, the left-hand side controls $V_K$ up to the first variance term. To see this, recall that $J$ is the last active iteration within the horizon $K$. By the definition of $V_K$ and
since $F(g)=\frac{1}{2}\|g\|^2$, we have $\frac{V_K-v_0}{8M^2} = \sum_{j=1}^{J-1}(j+1)^2 F(g_j) \leq \sum_{j=1}^{J-1}(j+2)(j+3)F(g_j)$, 
where the inequality uses
$(j+1)^2\leq(j+2)(j+3)$.
Since $w_J F(g_J)\geq 0$, the preceding weighted-telescoping
inequality therefore gives
\[
\frac{1}{8M^2}V_K
\le
\frac{v_0}{8M^2}
+\sum_{k=1}^{J}w_k\beta_k\langle g_{k-1},\Delta_{u_k}\rangle
+2M^2\sum_{k=1}^{J}w_k\beta_k^2.
\]
Using $d_k=k\langle g_{k-1},\Delta_{u_k}\rangle$ on $\{k<\tau\}$ and $d_k=0$ otherwise, we obtain
\[
V_K
\le
\sum_{k=1}^{K}\alpha_k d_k+c,
\qquad
\alpha_k\coloneqq 8M^2\frac{w_k\beta_k}{k},
\qquad
c\coloneqq v_0+16M^4\sum_{k=1}^{K}w_k\beta_k^2.
\]
For $\beta_k=4/(k+3)$, we have $\max_{k\le K}\alpha_k=\mathcal{O}(M^2K)$. Moreover, the first variance term satisfies $v_0\le 4M^2\normsq{g_0}$, and hence $c=\mathcal{O}(M^4K^2+M^2\normsq{g_0})$.

Applying \Cref{thm:freedman} with these $\alpha_k$ and $c$, and choosing
\[
x=C\left(M^2K\log(1/\gamma)+M\norm{g_0}\sqrt{\log(1/\gamma)}\right)
\]
for a sufficiently large numerical constant $C$, yields $\Pr[S_K\ge x]\le \gamma$. This finishes the proof.
\end{proof}

With the above high probability bound on the martingale noise term, the overall high probability complexity bound then follows immediately. 

\begin{proof}[Proof of \Cref{lem:ingd_grad_norm_bdd}]
Fix
\[
K=\left\lceil C\frac{M^2\log(1/\gamma)}{\varepsilon^2}\right\rceil
\]
for a sufficiently large numerical constant $C$. By \Cref{lem:mds_bdd}, there is a numerical constant $C_0$ such that, with probability at least $1-\gamma$,
\[
S_K\le C_0\left(M^{2}K\log(1/\gamma)+M\norm{g_0}\sqrt{\log(1/\gamma)}\right).
\]
We prove that \Cref{alg:paramfree_INGD} terminates within the first $K$ iterations on every outcome where this inequality holds.

Suppose, for contradiction, that this inequality holds but the algorithm has not terminated during the first $K+1$ iterations. Then \Cref{lem:ingd_recursive_bound} applies for every $s=1,\ldots,K$, and the stationarity check at the beginning of  iteration $K+1$  gives $\norm{g_K}>\varepsilon$, hence $F(g_K)>\varepsilon^2/2$. Define $\omega_s\coloneqq s(s+3)$. As in the proof of \Cref{lem:mninfw-convergence-inexp}, since $\omega_s(1-\beta_s)\le \omega_{s-1}$ for $s\ge 2$ and $\omega_1(1-\beta_1)=0$, an $\omega_s$-weighted telescope of \Cref{eq:one-step-recursion-fw} gives
\[
\omega_K F(g_K)
\le
\sum_{s=1}^{K}\omega_s\beta_s \langle g_{s-1}, \Delta_{u_s} \rangle
+2M^{2}\sum_{s=1}^{K}\omega_s\beta_s^{2}.
\]
Using $\beta_s=4/(s+3)$, the deterministic term satisfies
\[
2M^2\sum_{s=1}^{K}\omega_s\beta_s^2
=32M^2\sum_{s=1}^{K}\frac{s}{s+3}
\le 32M^2K.
\]
Moreover, $\omega_s\beta_s=4s$. Under the contradiction assumption, the algorithm reaches \Cref{line:infw-sample-y} in every iteration $s\le K$. Hence $d_s=s\langle g_{s-1},\Delta_{u_s}\rangle$ for every $s\le K$, and therefore $\sum_{s=1}^K s\langle g_{s-1},\Delta_{u_s}\rangle=S_K$. With $\norm{g_0}\le M$, we get
\[
\sum_{s=1}^{K}\omega_s\beta_s\langle g_{s-1}, \Delta_{u_s} \rangle
=4 S_K
\le
\mathcal{O}\left(M^2K\log(1/\gamma)\right).
\]
Combining the last two displays yields
\[
\omega_K F(g_K)
\le
\mathcal{O}\left(M^2K\log(1/\gamma)\right).
\]
Since $\omega_K=K(K+3)=\Theta(K^2)$, the choice of $C$ implies
\[
F(g_K)\le \mathcal{O}\left(\frac{M^2\log(1/\gamma)}{K}\right)<\frac{\varepsilon^2}{2},
\]
contradicting $F(g_K)>\varepsilon^2/2$. Therefore the algorithm terminates within $K=\mathcal{O}(M^2\log(1/\gamma)/\varepsilon^2)$ iterations with probability at least $1-\gamma$.
\end{proof}

\section{Convergence analysis of \mnperturbedfw}
\label{appsec:perinfw_con}

The analysis of \mnperturbedfw requires us to analyze the error introduced by the random perturbation. To that end,  \Cref{{lem:purterbation-diff}} bounds the difference between the normalized perturbed vector and the normalized original vector. Following this, \Cref{{lem:perturb_ingd_recursive_bound}} utilizes  \Cref{{lem:purterbation-diff}} to establish the FW-like one-step recursion associated with the iterates generated by \mnperturbedfw.

\begin{lem}
  \label{lem:purterbation-diff}
  Let $g \in \mathbb{R}^d$ be a non-zero vector, and let $\zeta \in \mathbb{R}^d$ be a perturbed non-zero vector such that $\norm{\zeta - g} \leq \frac{\eta}{2}\norm{g}$ for some $\eta \leq 1$. Then the normalized vectors $\widehat{g} \coloneqq \frac{g}{\norm{g}}$ and $\widehat{\zeta} \coloneqq \frac{\zeta}{\norm{\zeta}}$ satisfy:
  \[
    \norm{\widehat{g} - \widehat{\zeta}} \leq \eta.
  \]
\end{lem}
\begin{proof}
    We have by the triangle inequality that 
    \begin{align*}
        \|\widehat{g}-\widehat{\zeta}\|&= \left\| \frac{g-\zeta}{\|g\|} + \left( \frac{\zeta}{\|g\|} - \frac{\zeta}{\|\zeta\|} \right)\right\|\leq \frac{\|g-\zeta\|}{\|g\|} + \left\|\frac{\zeta}{\|g\|} - \frac{\zeta}{\|\zeta\|}\right\|.\numberthis\label{eq:shorterproofineq1}
    \end{align*} We now simplify the last term above,  applying triangle inequality: 
    \begin{align*}
         \left\|\frac{\zeta}{\|g\|} - \frac{\zeta}{\|\zeta\|}\right\| &=  \|\zeta\| |\frac{1}{\|g\|}-\frac{1}{\|\zeta\|}| 
        = \frac{|\|\zeta\|-\|g\||}{\|g\|}\leq \frac{\|g-\zeta\|}{\|g\|}. \numberthis\label{eq:shorterproofineq2}
    \end{align*}Combining \Cref{eq:shorterproofineq1} and \Cref{eq:shorterproofineq2} with the assumption $\|\zeta-g\|\leq \frac{\eta}{2}\|g\|$ implies the claim. 
\end{proof}

\perturbedfwrecursion*

\begin{proof} First note that by Rademacher's theorem and the random sampling in \mnperturbedfw, all gradient queries are made at  points of differentiability almost surely. Moreover, the initialization and all subsequent sampled gradients lie in $\partial_{\delta} f(x)$, and hence $g_k \in \partial_{\delta} f(x)$ for all $k$. 
  Since $\zeta_k$ is sampled uniformly from positive measure set $B_{r_k}(g_{k-1})$, we have from Lemma 3 of \cite{davis2022gradient} that $f$ is differentiable almost everywhere along the line segment $[x, z_k]$. Define
  $$\bar{u}_k \coloneqq \E_{\tilde{\zeta}_k\stackrel{\mathrm{unif}}{\sim}[x,\,z_k]}[ \gradf(\tilde{\zeta}_k)],$$
  it follows from Lemma 3 of \cite{davis2022gradient} that
  $$\inner{\bar{u}_k}{ \widehat\zeta_k} = \frac{1}{\delta}\int_0^{\delta}\langle \gradf(x-\tau \widehat{\zeta}_k), \widehat{\zeta}_k\rangle d\tau = \frac{1}{\delta}\left(f(x)-f(x-\delta \widehat{\zeta}_k)\right).$$

  Then it follows from the $M$-Lipschitz property of $f$ that
  \begin{align*}
    \langle \bar{u}_k, \widehat{g}_{k-1} \rangle & = \langle \bar{u}_k, \widehat{\zeta}_k \rangle + \langle\bar{u}_k,\widehat{g}_{k-1} - \widehat{\zeta}_k\rangle   \\
                                                 & \le \frac{1}{\delta} (f(x)-f(x-\delta\widehat{\zeta}_k)) + M \norm{\widehat{g}_{k-1} -\widehat{\zeta}_{k}}   \\
                                                 & \le \frac{1}{\delta}(f(x)-f(x-\delta \widehat{g}_{k-1})) + 2 M \norm{\widehat{g}_{k-1} -\widehat{\zeta}_{k}} \\
                                                 & \le \frac{1}{2} \norm{g_{k-1}} + 2 M \beta_k,
  \end{align*}
  where the last inequality comes from the fact that the algorithm has not yet terminated in \Cref{line:FOalg-termination-by-descent}  at iteration $k$ and $\norm{\widehat{g}_{k-1} -\widehat{\zeta}_{k}} \le \eta_k = \beta_k$ (by \Cref{lem:purterbation-diff}).

  Next, it follows from the smoothness of the Lyapunov function $F(g)=\frac{1}{2}\norm{g}^{2}$ that 
  \begin{align*}
    F(g_{k}) & \le F(g_{k-1}) + \langle \nabla F(g_{k-1}), g_k - g_{k-1} \rangle + \frac{1}{2}\norm{g_k - g_{k-1}}^{2}                                                                                     \\
             & = F(g_{k-1}) + \langle g_{k-1}, \beta_k(\gradf(\tilde{\zeta}_k) - g_{k-1}) \rangle + \frac{\beta_{k}^{2}}{2} \norm{\gradf(\tilde{\zeta}_k) - g_{k-1}}^2                                                       \\
             & \le F(g_{k-1}) -\beta_k \norm{g_{k-1}}^2  + \beta_k\inner{g_{k-1}}{\gradf(\tilde{\zeta}_k)-\bar{u}_k} + \beta_k \norm{g_{k-1}} \inner{\bar{u}_k}{\widehat{g}_{k-1}} +   2{\beta_{k}^{2}}M^2 \\
             & \leq (1-\beta_k) F(g_{k-1}) + \beta_k \inner{g_{k-1}}{\Delta_{u_k}} + 4 M^2 \beta_k^2.
  \end{align*}

\end{proof}

With that, the following high probability complexity bound for \mnperturbedfw follows in the same manner as \Cref{lem:ingd_grad_norm_bdd}.

\begin{restatable}{lem}{pertgradnormbdd}
\label{lem:pertb_infw_grad_norm_bdd}
Let $f:\R^d\to\R$ be $M$-Lipschitz, and let $\{(u_k,g_k)\}$ be generated by \mnperturbedfw (\Cref{alg:paramfree_pertINGD}) initialized at a point $x$ with parameters $\varepsilon\in(0, 2M]$ and $\delta>0$. For any failure probability $\gamma \in (0,\tfrac{1}{2}]$, \mnperturbedfw terminates, with a probability at least $1-\gamma$, within
\begin{equation*}
    \mathcal{O}\left(\frac{M^{2}\log(1/\gamma)}{\varepsilon^{2}}\right) \text{ calls to the first-order oracle $\stdoracle$.}
\end{equation*}

\end{restatable}

\section{Convergence analysis of \anytimefw}\label{appsec:anytime}
The goal of this section is to prove \Cref{thm:anytime_infw} (analyzing \anytimefw (\Cref{alg:anytime_infw_new})), which we restate below and prove in \Cref{appsec:anytime_proof}, with all supporting lemmas proved in \Cref{sec:auxiliary_anytime}. 
\anytimethm*

\paragraph{Outline of proof of \Cref{thm:anytime_infw}.} 
As noted in \Cref{{sec:section4}}, for any fixed $\varepsilon>0$, the analysis 
seeks to bound the first time \Cref{alg:anytime_infw_new} finds an $(\varepsilon, \varepsilon)$-stationarity certificate. To this end, we first show a lower bound on the amount of decrease in function value in any accepted descent step (\Cref{lem:anytime_all_descents_large}); combining this with the assumption that the function is  bounded from  below, we obtain an upper bound on the number of descent steps before an $(\varepsilon, \varepsilon)$-certificate is stored (\Cref{cor:outerloopcountanytime}). A crucial difference from prior fixed-scale works on algorithms for Goldstein stationarity is the inner while loop (\Cref{ln:while}), which searches for the best radius for any given iterate (indeed, this is a key feature that lends ``anytime''-ness to our algorithm). So the final crucial component of the analysis is to show that this inner while loop terminates, without any  oscillatory behavior (\Cref{cor:whileloopterminates}). 
\subsection{Auxiliary lemmas for
\texorpdfstring{\Cref{thm:anytime_infw}}
{Theorem \getrefnumber{thm:anytime_infw}}}\label{sec:auxiliary_anytime}

\subsubsection{Bounding the total descent} 
The goal of this section is to prove an upper bound on the total number of descent steps (\Cref{{cor:outerloopcountanytime}}), for which we first prove  \Cref{{lem:anytime_all_descents_large}}. 

\begin{lem}\label{lem:anytime_all_descents_large} Consider the setup in \Cref{{thm:anytime_infw}}. 
    Fix $\varepsilon>0$. Consider any step of  \anytimefw (\Cref{alg:anytime_infw_new})  that goes through Case 1 (\Cref{line:case1_aa}) before $\stoptimeanytimemninfw(\varepsilon)$ (cf. \Cref{eq:mninfw_calls_before_eps}). Suppose this occurs in outer iteration $t$. Then 
    the following holds: \[f(x_{t+1})\leq f(x_t) - \Omega(\varepsilon^2).\] 
\end{lem}
\begin{proof} Suppose the algorithm steps into Case 1 at inner iteration $i$.  By design of the four cases in \anytimefw (\Cref{alg:anytime_infw_new}), this means the two conditions in \Cref{line:case1_aa} are satisfied: \[\|\doublegradti\|\leq 2\varepsilon_{t, i}\text{ and } \|\basegradti\|>\varepsilon_{t, i}.\numberthis\label{eq:appendix_case2}\] Since $\basegradti$ is the output of $\mnperturbedfw(x_t, \epsti, \epsti)$, 
the condition $\|\basegradti\|>\varepsilon_{t, i}$ implies that $\basegradti$ must satisfy the descent condition, i.e., \[f\left(x_t - \varepsilon_{t, i} \frac{\basegradti}{\|\basegradti\|}\right) \leq f(x_t) - \frac{\varepsilon_{t, i}}{2} \|\basegradti\|. \] By \Cref{line:final_alg_line_update_x} of \anytimefw,  this implies $f(x_{t+1})\leq f(x_t) - \frac{\varepsilon_{t,i}}{2}\|\basegradti\|.$ Since $\|\basegradti\|>\varepsilon_{t,i}$, \begin{align}
\label[prob]{eq:app_desc} \text{the decrease in function value going from $x_t$ to $x_{t+1}$ is at least $\tfrac{\varepsilon_{t,i}^2}{2}$}. \end{align} Next, as per \Cref{eq:appendix_case2}, we also have $\|\doublegradti\|\leq 2\varepsilon_{t,i}$. If $j'$ is the call index of $\mnperturbedfw$ corresponding to this computation of $\doublegrad_{t, i}:= \mnperturbedfw(x_{t}, 2\epsti, 2\epsti)$ in \Cref{line:before_case_one}, then  $\varbest^{(j')}\leq 2\epsti$ (due to $\updatebest$). Combining this with our assumption that $j'< \stoptimeanytimemninfw(\varepsilon)$
then lets us conclude that  $2\varepsilon_{t,i}>{\varepsilon}$. 
Plugging this into the descent bound from \Cref{{eq:app_desc}} yields the claim. 
\end{proof}

\begin{cor} \label{cor:outerloopcountanytime} Consider the setup in \Cref{{thm:anytime_infw}}.  Fix $\varepsilon>0$. 
Before $\stoptimeanytimemninfw(\varepsilon)$ (cf. \Cref{eq:mninfw_calls_before_eps}) 
the total number of occurrences of Case 1 in \anytimefw (\Cref{alg:anytime_infw_new}) is at most $O(\Delta\varepsilon^{-2})$. 
\end{cor}
\begin{proof} 
    By \Cref{lem:anytime_all_descents_large}, every occurrence of Case 1 before $\stoptimeanytimemninfw(\varepsilon)$ decreases the function value by at least $\Omega(\varepsilon^2)$. Combining this with the assumption that the function is bounded  from below with a suboptimality gap at most $\Delta$ yields the claim.
\end{proof}

\subsubsection{Bounding the iterations in the while loop}\label{appsec:whileloopboundanytime} 
The goal of this section is to prove \Cref{{cor:whileloopterminates}} providing a bound on the iteration complexity of the while loop (\Cref{ln:while}) of \Cref{alg:anytime_infw_new}. We do so by analyzing (in \Cref{{lem:case2-chain-bound}}, \Cref{{lem:case3chain}}, and \Cref{lem:case4-behaviour}) the behavior of the four cases within it. 
\begin{lem}\label{lem:case2-chain-bound}  Consider the setup in \Cref{{thm:anytime_infw}}. 
   Fix an outer iteration of the algorithm, and  
   let $C_i\in \{1, 2, 3, 4\}$ be the case encountered by  \anytimefw (\Cref{alg:anytime_infw_new})  in  iteration $i$ of the while loop (\Cref{ln:while}) inside this  outer iteration. Then \[C_i = 2 \implies C_{i+1} \in \{1, 2\} \quad\text{ and } \quad C_i = 4\implies C_{i+1} \in \{1, 2\}.\] Consequently, the sequence of non-terminal cases encountered is non-oscillatory and has the form  \[\left(\underbrace{3, 3, \dotsc, 3}_\text{a {times}},  \underbrace{4}_\text{b {times}}, \underbrace{2, 2, \dotsc, 2}_{\text{c times}}\right),\] where $a, c \geq 0$ and $b\in \left\{0, 1\right\}$. If Case~1 occurs, it is terminal.
\end{lem}
\begin{proof} 
    Let us suppose the index of the outer iteration is $t$. 
    Suppose first $C_i=2$. By definition, this implies \[\|\doublegradti\|> 2\varepsilon_{t,i}\text{ and } \|\basegradti\|>\varepsilon_{t,i}.\] As per \Cref{line:do_case2},  the algorithm then sets \[\varepsilon_{t,i+1} = 2\varepsilon_{t,i}\text{ and } \basegrad_{t,i+1}=\doublegrad_{t,i}.\] Writing the earlier condition in terms of this new notation, \[\|\basegrad_{t,i+1}\|=\|\doublegrad_{t,i}\|>2\varepsilon_{t,i}=\varepsilon_{t,i+1}.\] In other words, in the next inner iteration $i+1$, it cannot be that $\|\basegrad_{t, i+1}\|\leq\varepsilon_{t,i+1}$, which means Cases 3 or 4 cannot occur. Therefore, $C_{i+1}\in\{1, 2\}$. 
    This proves the first assertion. Next, suppose that  $C_i=4$. Then by \Cref{line:case4_aa} and \Cref{line:do_case4},    we have  \[\|\basegrad_{t, i+1}\|>\varepsilon_{t,i+1},\]  which means the next case cannot be Case 3 or 4. This proves the second assertion. Therefore, all occurrences of Case~3 precede any occurrence of Cases~4 or 2. Case~4 can occur at most once, and any occurrences of Case~2 come thereafter. This proves the claimed sequence; finally, if Case~1 occurs, it exits the while loop and is thus terminal. 
\end{proof}

\begin{lem}\label{lem:case3chain}
Consider the setup in \Cref{{thm:anytime_infw}}, and   fix $\varepsilon>0$.  In an execution of \anytimefw (\Cref{alg:anytime_infw_new}) before $\stoptimeanytimemninfw(\varepsilon)$,  
 a consecutive chain of Case 3 occurrences in the while loop (\Cref{ln:while})  has length at most 
 $O\left(\log\left(\frac{M\Delta}{\varepsilon^3}\right)\right)$.
\end{lem}
\begin{proof}  By \Cref{{lem:case2-chain-bound}}, \anytimefw (\Cref{alg:anytime_infw_new}) can stay in Case 3 in a chain of consecutive iterations  only at the start of the inner while loop. Suppose this occurs in the outer iteration $t$. 
Then its initial search radius is $\varepsilon_{t, 1}$.   If $t=1$, we have \[\varepsilon_{t, 1} = \varepsilon_{1, 1}.\numberthis\label{eq:app_case3chain_1}\] For $t>1$, we have $\varepsilon_{t, 1} = \varepsilon_{t-1}$ where $\varepsilon_{t-1}$ was used in \Cref{{line:final_alg_line_update_x}} to take a  step from $x_{t-1}$ to $x_t$, which by the guarantee  in \Cref{eq:app_desc} decreases the function value by at least $\Omega(\varepsilon_{t-1}^2)$. Since the initial assumption is that the suboptimality gap of the algorithm is at most  $\Delta$, it implies \[\varepsilon_{t,1} = \varepsilon_{t-1}\leq 2\sqrt{\Delta}.\numberthis\label{eq:app_case3chain_2}\]    Therefore, by \Cref{eq:app_case3chain_1} and \Cref{eq:app_case3chain_2}, we have \[\varepsilon_{t, 1}\leq \max(\varepsilon_{1,1}, \sqrt{2\Delta}).\] Next, since Case 3 halves the search radius, and since  before $\stoptimeanytimemninfw(\varepsilon)$ a Case 3 occurrence can happen only at a scale larger than $\varepsilon$, it must mean that starting from $\varepsilon_{t, 1}$, \begin{equation}\label[prob]{eq:app_case3chain_gen} \text{there are at most } O\left(\log\left(\frac{\varepsilon_{t, 1}}{\varepsilon}\right)\right) \text{occurrences of Case 3} \end{equation} before $\stoptimeanytimemninfw(\varepsilon)$.
Plugging  \Cref{eq:app_case3chain_gen} and the initialization $\varepsilon_{1, 1}= \|\nabla f(x_1)\|\leq M$ into the above bound yields the claim.   
\end{proof}

\begin{lem}\leavevmode\phantomsection\label{lem:case4-behaviour} Consider the setup in \Cref{{thm:anytime_infw}}. 
  Fix $\varepsilon>0$.  
  Before $\stoptimeanytimemninfw(\varepsilon)$ (cf. \Cref{eq:mninfw_calls_before_eps}), any consecutive chain of Case 2 occurrences in the while loop of \anytimefw (\Cref{alg:anytime_infw_new}) has length at most 
  $O\left(\log\left(\frac{\Delta}{\varepsilon^2}\right)\right)$. 
\end{lem}
\begin{proof}
Suppose that the algorithm sees a chain of $\ell$ consecutive occurrences of Case 2. 
Suppose the arguments to $\mnperturbedfw$ at the start of this chain are $(x_t, \varepsilon_{t, s}, \varepsilon_{t, s})$.
Since Case 2 doubles the search radius, we have  \[\varepsilon_{t, s+\ell-1} = 2^{\ell-1} \varepsilon_{t, s}.\numberthis\label{eq:case2chain_1}\]By the condition required to  enter Case 2, we must have \[ \|\doublegrad_{t, \ell+s-1}\| > 2\varepsilon_{t, \ell+s-1}\quad \text{and}\quad \|\basegrad_{t, \ell+s-1}\| >\varepsilon_{t, \ell+s-1}. \] Since $\basegrad_{t, \ell+s-1}$ is the output of $\mnperturbedfw$, the above lower bound on the gradient implies that \[ f\left(x_t - \varepsilon_{t, \ell+s-1} \cdot \frac{\basegrad_{t, \ell+s-1}}{\|\basegrad_{t, \ell+s-1}\|}\right) - f(x_t) \leq -\Omega(\varepsilon_{t, \ell+s-1}^2).\numberthis\label{eq:case2chain_2}\] 
Additionally, the setup assumes 
the function to be bounded from below, which means, by combining \Cref{eq:case2chain_1} and \Cref{eq:case2chain_2}, that up to constants, \[\ell \leq \log\left(\frac{\Delta}{\varepsilon_{t, s}^2}\right).\numberthis\label{eq:case2chain_3}\]
It remains to lower bound $\varepsilon_{t, s}$. First, if $\varepsilon>\varepsilon_{1,1}$, then  $\stoptimeanytimemninfw(\varepsilon) = 0$. Hence,  before  $\stoptimeanytimemninfw(\varepsilon)$, we may assume that $\varepsilon_{1, 1}>\varepsilon$.  
If Case 2 occurs at the start of the while loop of the outer iteration $t=1$, then $\varepsilon_{t, s} = \varepsilon_{1, 1}>\varepsilon$. Otherwise,  we  show that $\varepsilon_{t, s}\geq \frac{\varepsilon}{2}$. By \Cref{lem:case2-chain-bound}, Case 2 could have been preceded by Cases 3 or 4, or it could have started at the beginning of the outer iteration in consideration. If Case 2 was preceded by Case 3, then  $\|\basegrad_{t, s-1}\|\leq \varepsilon_{t, s-1}$; by the assumption that the steps in consideration occur before $\stoptimeanytimemninfw(\varepsilon)$, this means $\varepsilon_{t, s-1} > \varepsilon$. Since Case 3 halves the radius, we have that $\varepsilon_{t, s} > \frac{\varepsilon}{2}$. By a similar argument for Case 4 and Case 1, one can conclude $\varepsilon_{t, s} > \frac{\varepsilon}{2}$, which implies that, up to constants, \[ \varepsilon_{t, s}\geq \frac{\varepsilon}{2}.\] 
Combining this with the  bound on $\ell$ in \Cref{eq:case2chain_3} yields the claim.   
\end{proof}

\begin{cor}\label{cor:whileloopterminates} Fix $\varepsilon>0$. Consider any outer iteration of \anytimefw that begins before $\stoptimeanytimemninfw(\varepsilon)$. Within $O\left(\log\left(\frac{M\Delta}{\varepsilon^3}\right)\right)$  
calls to \mnperturbedfw in that outer iteration, either the while loop (\Cref{ln:while})  reaches Case~1 or an $(\varepsilon, \varepsilon)$-stationary certificate is found.  
\end{cor}
\begin{proof}
    This is a corollary of \Cref{lem:case2-chain-bound}, \Cref{lem:case3chain}, and \Cref{lem:case4-behaviour}: By \Cref{lem:case2-chain-bound}, we see no oscillations between cases within one while loop, with the lengths of Case 2 and Case 3 blocks  bounded in \Cref{lem:case3chain}, and \Cref{lem:case4-behaviour}. Finally, each iteration of the while loop corresponds to at most two calls to $\mnperturbedfw$. Putting these together yields the claim. 
\end{proof}

\subsection{Proof of
\texorpdfstring{\cref{thm:anytime_infw}}
{Theorem \getrefnumber{thm:anytime_infw}}}
\label{appsec:anytime_proof}
\begin{proof}[Proof of \Cref{{thm:anytime_infw}}] 
Before $\stoptimeanytimemninfw(\varepsilon)$, the  total number of completed outer loop iterations in \anytimefw (\Cref{alg:anytime_infw_new})   equals the number of Case 1 occurrences and is bounded in \Cref{cor:outerloopcountanytime}. The target certificate may be found in one additional outer iteration. By \Cref{cor:whileloopterminates}, within each such outer iteration, after the stated (logarithmic) number of calls to $\mnperturbedfw$, either Case~1 is reached, or the target certificate is found. Combining these  bounds gives $\stoptimeanytimemninfw(\varepsilon)\leq\anytimeoraclecallslogfactor$, where $\anytimeoraclecallslogfactor$ is as defined in the statement of \Cref{{thm:anytime_infw}}.

\looseness=-1Now, set $\eta:= \frac{\gamma}{\anytimeoraclecallslogfactor}$. Enumerate the calls to $\mnperturbedfw$ chronologically. Conditioned on the history before any such call, its center and search scale are fixed; therefore, applying \Cref{{lem:pertb_infw_grad_norm_bdd}} with failure probability $\eta$ shows that the conditional probability that this call exceeds its prescribed oracle budget is at most $\eta$. A  union bound over at most  $\anytimeoraclecallslogfactor$ calls then shows that, with probability at least $1-\gamma$, every call made before the target certificate is found terminates within its allotted oracle budget. Under this event, the preceding argument implies that $\anytimefw$ finds an $(\varepsilon, \varepsilon)$-stationary certificate   in $\anytimeoraclecallslogfactor$ calls to 
 $\mnperturbedfw$. 

\looseness=-1We now bound the number of calls to the first-order oracle $\stdoracle$ defined in \Cref{{eq:standard-oracle-def}}. Consider one outer iteration $t$ before $\stoptimeanytimemninfw(\varepsilon)$. Let $\varepsilon_{t, i}$ denote the search radius input to \mnperturbedfw in this iteration. By the same argument as in \Cref{{lem:case4-behaviour}}, we have $\varepsilon_{t, i}>\frac{\varepsilon}{2}$. Moreover, by \Cref{lem:case2-chain-bound}, the search radius first possibly decreases by half, then possibly doubles, until either Case~1 is reached or the target certificate is found; therefore, any given search radius is used at most twice. As each inner iteration involves calls at two adjacent radii, each radius is used in at most four calls to \mnperturbedfw. Let $\rho_{\textrm{min}}$ denote the smallest radius used in these calls before Case~1 is reached or the target certificate is found. As established above, $\rho_{\textrm{min}}\geq \varepsilon/2$. Then, via an argument about the sum of a geometric series, the sum of the inverse squared radii over all calls in this  outer iteration is at most $O(\varepsilon^{-2})$. On the high-probability event established above, we conclude that one outer iteration uses at most $O\left(\frac{M^2}{\varepsilon^2}\log(1/\eta)\right)$ calls to $\stdoracle$. Combining with \Cref{{cor:outerloopcountanytime}} and the value of $\eta$ yields the claim. 
\end{proof}


\end{document}